\documentclass{article}
\PassOptionsToPackage{hyphens}{url}
\newif\ifemsstyle
\IfFileExists{ems-journal.sty}{\emsstyletrue}{\emsstylefalse}
\ifemsstyle
  \usepackage[lang=american,mode=submission]{ems-journal}
  \makeatletter
  \ems@check{journal}{???}{\let\ps@titlepage\ps@empty}{}
  \makeatother
\else
  \usepackage[T1]{fontenc}
  \usepackage{lmodern,amsmath,amssymb,amsthm}
  \usepackage[textwidth=140mm,textheight=210mm]{geometry}
  \usepackage[hidelinks]{hyperref}
\fi
\usepackage{xcolor}
\usepackage{microtype,xurl}
\hypersetup{hidelinks,
 pdftitle={The Br\'ezis--Strauss Decomposition and Its Applications},
 pdfauthor={Rodrigo Bañuelos, Mähdi Hormozi, Alexander Volberg}}
\numberwithin{equation}{section}
\newtheorem{theorem}{Theorem}[section]
\newtheorem{lemma}[theorem]{Lemma}
\newtheorem{proposition}[theorem]{Proposition}
\newtheorem{corollary}[theorem]{Corollary}
\theoremstyle{remark}
\newtheorem{remark}[theorem]{Remark}
\newcommand{\R}{\mathbb R}

\newcommand{\bD}{\mathbb D}
\allowdisplaybreaks[2]
\begin{document}
\title{The Br\'ezis--Strauss Decomposition and Its Applications}
\ifemsstyle
\titlemark{The Br\'ezis--Strauss Decomposition and Its Applications}
\emsauthor{1}{\givenname{Rodrigo}\surname{Ba\~nuelos}}{R.~Ba\~nuelos}
\emsauthor{2}{\givenname{M\"ahdi}\surname{Hormozi}}{M.~Hormozi}
\emsauthor{3}{\givenname{Alexander}\surname{Volberg}}{A.~Volberg}
\Emsaffil{1}{\department{Department of Mathematics}
 \organisation{Purdue University}\city{West Lafayette, IN}
 \zip{47907}\country{USA}\affemail{banuelos@purdue.edu}}
\Emsaffil{2}{\organisation{Beijing Institute of Mathematical Sciences and Applications}
 \city{Beijing}\zip{101408}\country{China}\affemail{hormozi@bimsa.cn}}
\Emsaffil{3}{\department{Department of Mathematics}
 \organisation{Michigan State University}\city{East Lansing, MI}
 \zip{48824}\country{USA}\affemail{volberg@msu.edu}}
\else
\author{Rodrigo Ba\~nuelos \and M\"ahdi Hormozi \and Alexander Volberg}
\date{}
\maketitle
\fi

\begin{center}
    \textit{To Haim Br\'ezis and Walter Strauss}
\end{center}

\begin{abstract}
We develop a dominated Br\'ezis--Strauss decomposition for positive
contraction semigroups on $L^1$ and $L^2$. The decomposition, an
$L^2$ estimate, and a quadratic cancellation give a centered
weak-type $(1,1)$ principle for local and nonlocal operators.
We determine the exact weak-type norm of every scalar second-order
Riesz multiplier with complex symmetric coefficient matrix.
This norm is twice the radius of the smallest disk containing
zero and the symbol range. We also obtain the full Hilbert--Schmidt
Hessian bound $2\sqrt{1-1/n}$ for $n\ge2$, which is sharp in dimensions two
and three. In every dimension $n\ge2$, both Helmholtz--Leray projections
have weak-type norm $1$.
For ratios of strongly commuting self-adjoint sub-Markov generators,
the best uniform coefficient is $1$. For L\'evy multipliers whose
modulations lie in the disk $|z-c|\le r$, the best uniform coefficient
is $r+\max\{r,|c|\}$, hence $2$ for the unit disk. We verify the $L^2$ bounds and
localization hypotheses in applications to local gradients, Riesz transforms
for the inverse Gaussian measure, gradients on countable products, Dunkl
gradients, the Riesz transform on flow trees, and time-independent
multipliers on compact Lie groups.

\end{abstract}
\ifemsstyle
\classification[42B15,47D07,60G44,60G51]{42B20}
\maketitle
\fi
\tableofcontents
\newpage 
\section{Introduction}
In a relatively short paper, 24 pages, published in 1973 Haim Br\'ezis and Walter Strauss proved a result in functional analysis, which, in more than 40 years later becomes the key (even a lock pick) to open many previously  intractable harmonic analysis problem. Below it is presented as Theorem \ref{lemma:dominated}. In principle it is a certain clever variant of the Calder\'on--Zygmund decomposition. In recent days it was instrumental in solving the following problems: dimension free weak type estimate for the vector of Riesz transforms in $\R^n$ \cite{OSS},  Iwaniec'  problem on computing exact norm of Ahlfors--Beurling transform, the analog for differential forms, the quasiconvexity of Sverak's function. In the present article we use it to show that a huge number of singular operators have the weak bound independent of dimension. 

Starting from the $L^1$ theory of Br\'ezis and Strauss \cite{BS},
we decompose each $f$ in $L^1\cap L^2$ as
$(B+\delta)v+g$, where $g$ is bounded
and $v$ vanishes outside the exceptional set. We develop a dominated
version of this decomposition and a centered endpoint estimate that also
controls nonlocal contributions outside the exceptional set.

Obstacle and partial balayage methods already give dimension-free
endpoint bounds for several Riesz transforms
\cite{GaussianHessian,Chen,GM,Mukherjee,OSS}.
Ouhabaz \cite[Theorems~1.1 and~1.3, Remark~1.2]{OuhabazEndpoint2026}
proves a complex decomposition and a local criterion for
$L^1$-contractive form generators, without positivity or
self-adjointness. Here positivity couples the complex equation to
a nonnegative one and supplies the additional pointwise comparison
needed for the nonlocal argument. No form assumption or
self-adjointness is imposed on the abstract generator.

\subsection{The decomposition and centered estimate}
Let $-B$ generate consistent positive contraction semigroups,
strongly continuous on $L^1$ and $L^2$. For $f\in L^1\cap L^2$
and $h,\delta>0$, Theorem~\ref{lemma:dominated} gives
\[
 |f|=(B+\delta)u+G,\qquad f=(B+\delta)v+g,
\]
where $u\ge|v|$, $|g|\le G\le h$, $G=h$ on $E=\{u>0\}$,
and $\delta\|u\|_1+\|G\|_1\le\|f\|_1$. Consequently,
\[
 h\mu(E)\le\|f\|_1,\qquad \|g\|_2^2\le h\|f\|_1.
\]
For $R=DB^{-1}$, defined by bounded $L^2$ factorization, write
$R_\delta=D(B+\delta)^{-1}$. Then
$R_\delta f=Dv+R_\delta g$. If $D$ vanishes on zero sets,
the two preceding estimates and an $L^2$ bound with coefficient $c$
give $\|Rf\|_{1,\infty}\le2c\|f\|_1$.

The main refinement is Theorem~\ref{thm:centered}. Under its
$L^2$ and domain assumptions, a pointwise linear map $C$ and
radius $r$ satisfying
\[
 \|C\|_\infty\le r,\qquad
 \sup_{\delta>0}\|R_\delta-C\|_{2\to2}\le r,\qquad
 \mathbf1_{E^c}\|(D-CB)v\|\le r\mathbf1_{E^c}(-Bu)
\]
give $\|Rf\|_{1,\infty}\le2r\|f\|_1$.
Since $\|(R_\delta-C)g\|_2\le r\|G\|_2$, the term
$-r^2\|G\|_2^2$ in the level-set estimate
absorbs the $L^2$ contribution of the remainder. Taking $C=0$ gives the
uncentered domination estimate. Theorem~\ref{thm:main}\textup{(ii)}
allows an enlarged exceptional set.

\medskip

\noindent{\bf Acknowledgement.} In this work we used OpenAI to find several of the numerous applications of the main Theorem \ref{lemma:dominated} that follows the idea of Br\'ezis--Strauss from \cite{BS}.  We checked the corresponding places manually and are responsible for the correctness.

\medskip

\subsection{Main results}
For a nonempty compact set $K\subset\mathbb C$, write
\[
 \operatorname{rad}K=\min_{c\in\mathbb C}\max_{z\in K}|z-c|.
\]
Let $A=A^T\in\mathbb C^{n\times n}$, where the transpose is not the
conjugate transpose, and define
\begin{align}
 m_A(\xi)&=\frac{\xi^TA\xi}{|\xi|^2}\quad(\xi\ne0),
 &m_A(0)&=0,\qquad \widehat{T_Af}=m_A\widehat f,
 \label{eq:complex-symbol}\\
 W_A&=\{\theta^TA\theta:\theta\in\mathbb R^n,\ |\theta|=1\},
 &r_A&=\operatorname{rad}(\{0\}\cup W_A).
 \label{eq:complex-range}
\end{align}
The vectors defining $W_A$ are real. No simultaneous diagonalization
of $\operatorname{Re}A$ and $\operatorname{Im}A$ is assumed.

\begin{theorem}\label{thm:complex}
For every $n\ge1$ and every $A=A^T\in\mathbb C^{n\times n}$,
$T_A$ has a unique continuous extension from $L^1\cap L^2$ to
$L^1(\mathbb R^n;\mathbb C)$. This extension takes values in
$L^{1,\infty}(\mathbb R^n;\mathbb C)$ and satisfies
\begin{equation}\label{eq:complex-norm}
 \|T_A\|_{L^1(\mathbb R^n;\mathbb C)\to
                      L^{1,\infty}(\mathbb R^n;\mathbb C)}
 =2r_A.
\end{equation}
Writing $D_A=-\sum_{j,k=1}^nA_{jk}\partial_j\partial_k$ and
$Q=(0,1)^n$, one also has
\begin{equation}\label{eq:complex-potential-sharpness}
 \sup_{\substack{u\in C_c^\infty(Q;\mathbb C)\\\Delta u\ne0}}
 \frac{\|D_Au\|_{1,\infty}}{\|\Delta u\|_1}=2r_A.
\end{equation}
\end{theorem}

The centered estimate gives the upper bound. For sharpness, finite
martingales are realized by smooth Hessian splittings; two or three
contact points determine the smallest containing disk.
For real symmetric $A$ with extreme eigenvalues $a\le b$, the norm
is $\max\{|a|,|b|,b-a\}$. Corollary~\ref{cor:levy-spectrum}
also proves sharpness for nonnegative smooth functions.

\begin{theorem}\label{thm:hessian-upper}
For $n\ge2$, the transform $H_n=\nabla^2(-\Delta)^{-1}$ extends
uniquely from $L^1\cap L^2$ to all real- or complex-valued functions in $L^1$, with
\begin{equation}\label{eq:hessian-upper}
 \|H_nf\|_{L^{1,\infty}(\mathbb R^n;\mathbb C^{n\times n}_{\mathrm{HS}})}
 \le2\sqrt{1-\frac1n}\,\|f\|_1.
\end{equation}
\end{theorem}
The coefficient is sharp for $n=2,3$; higher-dimensional sharpness
is not asserted. The same operator-valued principle gives the
exact coefficient $1$ for both Helmholtz--Leray projections
(Theorem~\ref{new:app:helmholtz}).

\begin{theorem}
\label{thm:markov}
Let $(X,\mu)$ be $\sigma$-finite. Let $A,B$ be nonnegative
strongly commuting self-adjoint operators on $L^2(X,\mu)$, and
suppose $e^{-tA}$ and $e^{-tB}$ are sub-Markovian.
Define $A(A+B)^{-1}$ by joint spectral calculus, with value zero
on $\ker(A+B)=\ker A\cap\ker B$. Then this operator has a unique
continuous extension to $L^1(X,\mu;\mathbb C)$ and
\begin{equation}\label{eq:markov-weak}
 \|A(A+B)^{-1}f\|_{1,\infty}\le\|f\|_1.
\end{equation}
The coefficient $1$ is optimal uniformly over this class, even
for $f\ge0$ on a two-point probability space.
\end{theorem}

Here the center and radius are $I/2$ and $1/2$; positivity of
the two semigroups verifies the required zero-set domination.

For the L\'evy multipliers of \cite{BBB,BB}, the same domination
principle answers the endpoint question recorded in
\cite[Remark~1.2]{Perlmutter}. The symbol $m$ is $a/b$ for $b>0$ and
zero for $b=0$. To form $a$, we multiply the jump integrand in $b$
by $\phi$ and the Gaussian integrand by $\psi$ (see
Subsection~\ref{sec:levy}).

\begin{theorem}\label{thm:levy}
Every multiplier \eqref{eq:levy-m} with $|\phi|,|\psi|\le1$ has a unique continuous extension
$T_m:L^1(\mathbb R^n;\mathbb C)\to L^{1,\infty}(\mathbb R^n;\mathbb C)$
satisfying
\begin{equation}\label{eq:levy-weak}
  \lambda\bigl|\{x\in\mathbb R^n:|T_m f(x)|>\lambda\}\bigr|
 \le 2\|f\|_1,\qquad \lambda>0.
\end{equation}
The coefficient $2$ is optimal in every fixed dimension. It remains
optimal for one fixed symmetric four-point jump measure, no Gaussian
part, a modulation taking only the values $1$ and $-1$, and nonnegative
$f\in C_c^\infty(\mathbb R^n)$.
\end{theorem}

The coefficient is optimal for the class, rather than for every
member. A disk $|z-c|\le r$ containing the modulations gives the
sharp universal refinement $r+\max\{r,|c|\}$
(Lemma~\ref{lem:levy-disk} and Appendix~\ref{app:disk-sharpness}).

In \cite[Theorem~1.2]{OsekowskiWeak2014}, Os\k{e}kowski established weak-type
$(p,p)$ inequalities for L\'evy multipliers for $1<p<\infty$,
with applications to the Beurling--Ahlfors transform and its real
and imaginary parts. In \cite[Theorem~1.2]{OsekowskiSharp2014}, he proved sharp
weak-type $(p,p)$ inequalities for $2\le p<\infty$ for L\'evy
multipliers with $[0,1]$-valued modulations. The constants are
already sharp for nontrivial partial sums of the second-order
Riesz transforms $R_j^2$. The constants in
\cite{OsekowskiWeak2014} for $1<p<2$ diverge as $p\downarrow1$,
so those estimates do not yield the weak-type $(1,1)$ bound
established here.

%
Bruno and Sj\"ogren \cite[Theorem~1.1]{InverseScalar} proved that in
the isotropic inverse Gaussian setting a scalar Riesz transform of positive
order is of weak type $(1,1)$ exactly in orders one and two.
Corollary~\ref{cor:inverse-ou} gives explicit bounds for the full gradient
and Hessian for every stable drift, with constants independent of the
dimension and the matrices when the drift is normal in covariance coordinates.\par
\paragraph{Organization.}
Sections~\ref{sec:principle}--\ref{sec:endpoint} prove the decomposition
and endpoint principles. Sections~\ref{new:sec:complex}--\ref{sec:nonlocal}
give the sharp second-order and nonlocal applications, including
independent-generator ratios and compact Lie groups.
Section~\ref{sec:local} verifies the $L^2$ and localization estimates for
local gradients, inverse Ornstein--Uhlenbeck transforms, products,
reflections, and the flow-tree Riesz transform. The appendices give the Hessian and disk
sharpness arguments and the Hermite estimates for the inverse Gaussian measure.

We work on $\sigma$-finite measure spaces $(X,\mu)$ and use
\[
 \|F\|_{1,\infty}
   =\sup_{\lambda>0}\lambda\mu\{x:\|F(x)\|>\lambda\}.
\]
The weak-type norm of an operator is the least constant in the
corresponding inequality. Scalar functions may be complex-valued,
and linear operators are complex-linear unless a real restriction
is stated. Positivity refers to the underlying real operator.
Hilbert-valued targets may be measurable
fields of separable Hilbert spaces, as for cotangent bundles.
For matrices, $|\cdot|_{\mathrm{HS}}$ denotes the
Hilbert--Schmidt norm; unqualified norms of matrix-valued Hessians
use this norm as well. Our Fourier transform is
$\widehat f(\xi)=\int_{\mathbb R^n}e^{-ix\cdot\xi}f(x)\,dx$.

\section{The dominated Br\'ezis--Strauss decomposition}\label{sec:principle}
We solve the equations for $|f|$ and $f$ together. The potentials
satisfy $|v|\le u$, and the remainders satisfy $|g|\le G$. The mass estimate and the pointwise comparison
will be used in the endpoint principles of Section~\ref{sec:endpoint}.

\subsection{The dominated decomposition}\label{sec:decomposition}

Let $(P_t)_{t\ge0}$ be consistent positive contraction semigroups on
$L^1$ and $L^2$, strongly continuous on both spaces. Denote their accretive
generators by $B_1$ and $B=B_2$, so that $P_t=e^{-tB}$ on $L^2$.
Self-adjointness is not required.

Under the resolvent maximum principle, the scalar equation below is
the case $\beta=h\operatorname{Sign}$ of Br\'ezis--Strauss
\cite[Theorem~1]{BS}; adding $\delta I$ supplies coercivity.
Their proof already uses monotone regularization and a resolvent
fixed point. We adapt that construction to obtain simultaneous
domination for complex-valued $f$ under the stated $L^1,L^2$ assumptions.
These assumptions do not include the resolvent maximum principle.
The scalar comparison supplies the $L^1$ estimate in this formulation.
The complex regularization and convergence argument are closely related
to \cite[Section~3]{OuhabazEndpoint2026}. That work assumes a closed
sectorial form and does not require positivity; here positivity yields
the simultaneous comparisons, without a form assumption. Related radial constructions for Banach-valued
$L^p$ functions, $p>1$, occur in \cite[Theorem~2.2]{He}.

\begin{theorem}
\label{lemma:dominated}
\label{lemma:positive}
For $f\in L^1\cap L^2$ and $h,\delta>0$, there are
$u,v\in D(B_1)\cap D(B)$ and $G,g\in L^1\cap L^2$ such that
\begin{gather}
 |f|=(B+\delta)u+G,\qquad f=(B+\delta)v+g,
 \label{eq:dominated-equations}\\
 u\ge0,\qquad |v|\le u,\qquad |g|\le G\le h,
 \qquad G=h\ \hbox{on }\{u>0\},
 \label{eq:dominated-bounds}\\
 \delta\|u\|_1+\|G\|_1\le\|f\|_1.
 \label{eq:mass}
\end{gather}
The nonnegative pair $(u,G)$ is unique. In particular,
\begin{equation}
\label{eq:obstacle-budgets}
 h\mu\{u>0\}\le\|f\|_1,
 \qquad \|g\|_2^2\le h\|f\|_1,
 \qquad 0\le-Bu\le h\quad\hbox{on }\{u=0\}.
\end{equation}
\end{theorem}

\subsection{Subgradients and resolvent contractions}
\label{prelim}
Let $\bD$ denote the open unit disc centered
at the origin.
We use the real Hilbert-space structure on $\mathbb C$,
with inner product $\operatorname{Re}(z\overline w)$.
Set $\phi(z)=|z|$. Its subdifferential is

\[
 \partial\phi)(z)=
 \begin{cases}
 \{z/|z|\},&z\ne0,\\
 \overline{\bD},&z=0.
 \end{cases}
\]
Indeed, at zero the subgradient condition is
$|\xi|\ge\operatorname{Re}(\xi\overline w)$ for every
$\xi\in\mathbb C$,
which is equivalent to $w\in\overline{\bD}$.
For a monotone graph $\mathcal A$, its resolvent $S=(I+\mathcal A)^{-1}$,
where defined, is firmly nonexpansive: the inclusions
$z-Sz\in\mathcal A(Sz)$ and $w-Sw\in\mathcal A(Sw)$ imply
\begin{equation}\label{nonexp}
 |Sz-Sw|^2\le\operatorname{Re}((z-w)\overline{Sz-Sw}).
\end{equation}
In particular, $S$ is nonexpansive.

For $\rho>0$ define, with both maps zero at the origin,
\[
 \beta_\rho(z)=\frac{z}{\max\{\rho,|z|/h\}},\qquad
 S_\rho(z)=z-\rho\beta_\rho(z)
          =(|z|-\rho h)_+\frac{z}{|z|}.
\]

Put $a=\rho h$. Then
\[
 S_\rho(z)=
 \begin{cases}
  z-a\dfrac{z}{|z|},&z\notin a\overline{\bD},\\
  0,&z\in a\overline{\bD}.
 \end{cases}
\]
The composite function $\psi_\rho(z)=|S_\rho(z)|=(|z|-a)_+$
has subdifferential
\[
 (\partial\psi_\rho)(z)=
 \begin{cases}
  \{z/|z|\},&z\notin a\overline{\bD},\\
  \{t z/|z|:0\le t\le1\},&z\in a\partial\bD,\\
  \{0\},&z\in a\bD.
 \end{cases}
\]
In particular, its subdifferential is $\{0\}$ on $a\bD$
and a radial segment on $a\partial\bD$.
The corresponding residual is
\[
 z-S_\rho(z)=
 \begin{cases}
  a\dfrac{z}{|z|}\in a(\partial\psi_\rho)(z),
       &z\notin a\overline{\bD},\\[4pt]
  z\in\{tz:0\le t\le1\}=a(\partial\psi_\rho)(z),
       &z\in a\partial\bD,\\[4pt]
  z,   &z\in a\bD.
 \end{cases}
\]
We verify \eqref{nonexp} for $S=S_\rho$ by considering three cases.

\emph{Both points in the closed disc.}
If $z,w\in a\overline{\bD}$, then $S_\rho(z)=S_\rho(w)=0$, and
\eqref{nonexp} is immediate.

\emph{Both points outside the closed disc.}
If $z,w\notin a\overline{\bD}$, write $z=r\zeta$ and $w=s\eta$,
where $r,s>a$ and $\zeta,\eta\in\partial\bD$. The radial formula gives
\begin{align*}
 &\operatorname{Re}\bigl((z-w)\overline{S_\rho(z)-S_\rho(w)}\bigr)
       -|S_\rho(z)-S_\rho(w)|^2\\
 &\qquad=a\operatorname{Re}\bigl((\zeta-\eta)
                    \overline{(r-a)\zeta-(s-a)\eta}\bigr)\\
 &\qquad=a(r+s-2a)\bigl(1-\operatorname{Re}(\zeta\overline\eta)\bigr)
       \ge0.
\end{align*}
This proves \eqref{nonexp} in this case.

\emph{The mixed case.}
By symmetry, assume $z\in a\overline{\bD}$ and
$w\notin a\overline{\bD}$. Write $w=s\eta$, where $s>a$ and
$\eta\in\partial\bD$. Since $S_\rho(z)=0$ and
$S_\rho(w)=(s-a)\eta$,
\begin{align*}
 \operatorname{Re}\bigl((w-z)\overline{S_\rho(w)}\bigr)
   &=(s-a)\bigl(s-\operatorname{Re}(z\overline\eta)\bigr)\\
   &\ge(s-a)^2=|S_\rho(w)|^2,
\end{align*}
because $\operatorname{Re}(z\overline\eta)\le|z|\le a$.
Thus \eqref{nonexp} holds in all cases, and $S_\rho$ is nonexpansive.

Also $|S_\rho(z)|=S_\rho(|z|)$, and $S_\rho$ is increasing on
$[0,\infty)$. Since $S_\rho(0)=0$, its pointwise action is
nonexpansive on both $L^1$ and $L^2$.

\subsection{Proof of the dominated decomposition}

\begin{proof}[Proof of Theorem~\ref{lemma:dominated}]
Put
\[
 Q_\rho=(I+\rho(B+\delta))^{-1}
 =\int_0^\infty e^{-(1+\rho\delta)t}P_{\rho t}\,dt.
\]
This representation shows that it is consistent on $L^1,L^2$, positive, and has norm at
most $(1+\rho\delta)^{-1}$ on both spaces. Its complexification
satisfies $|Q_\rho z|\le Q_\rho|z|$.
The two contractions
\[
 v\longmapsto Q_\rho(S_\rho(v)+\rho f),\qquad
 u\longmapsto Q_\rho(S_\rho(u)+\rho|f|)
\]
on $L^1\cap L^2$, equipped with the sum norm, have Lipschitz
constant at most $(1+\rho\delta)^{-1}<1$. The Banach fixed-point
theorem therefore gives unique fixed points $v_\rho,u_\rho$. Iterating both from zero gives
$|v_\rho|\le u_\rho$, since positivity and the preceding identities
preserve this comparison at every step. Thus, with
$g_\rho=\beta_\rho(v_\rho)$ and
$G_\rho=\beta_\rho(u_\rho)$,
\begin{gather*}
 (B+\delta)v_\rho+g_\rho=f,\qquad
 (B+\delta)u_\rho+G_\rho=|f|,\\
 |g_\rho|\le G_\rho\le h,
 \qquad u_\rho,v_\rho\in D(B_1)\cap D(B).
\end{gather*}

Since $u_\rho\ge0$ and $P_t$ is an $L^1$ contraction,
$\int B_1u_\rho=\lim_{t\to 0}
\frac1{t}\int(u_\rho-P_tu_\rho)\ge0$. Integration yields
\begin{equation}\label{eq:regularized-mass}
 \delta\|u_\rho\|_1+\|G_\rho\|_1\le\|f\|_1,
 \qquad \|g_\rho\|_2^2\le\|G_\rho\|_2^2
 \le h\|f\|_1=:M^2.
\end{equation}

Both potentials converge strongly in $L^2$ as $\rho\downarrow0$.

To see this for $v_\rho$, first note that
\begin{equation}\label{subgr}
 g_\rho\in h\,(\partial\phi)(v_\rho-\rho g_\rho)
 \quad\text{almost everywhere}.
\end{equation}
This follows directly from $g_\rho=\beta_\rho(v_\rho)$.
If $v_\rho\notin\rho h\,\overline{\bD}$, then $g_\rho=h v_\rho/|v_\rho|$ and
$v_\rho-\rho g_\rho$ is a positive multiple of $v_\rho$.
If $v_\rho\in\rho h\,\overline{\bD}$, then $g_\rho=v_\rho/\rho$, so
$v_\rho-\rho g_\rho=0$ and $|g_\rho|\le h$; hence
\eqref{subgr} follows from $(\partial\phi)(0)=\overline{\bD}$.
Here $\partial\phi$ is the subdifferential of the modulus,
evaluated at $v_\rho-\rho g_\rho$.

Subtract the equations at $\rho$ and $\sigma$ and use accretivity
of $B$ and monotonicity of $h\,\partial\phi$ to obtain
\begin{align*}
 \delta\|v_\rho-v_\sigma\|_2^2
 &\le-\operatorname{Re}\langle g_\rho-g_\sigma,
                      \rho g_\rho-\sigma g_\sigma\rangle\\
 &\le(\rho+\sigma)\|g_\rho\|_2\|g_\sigma\|_2
 \le(\rho+\sigma)M^2.
\end{align*}
The same argument applies to $u_\rho,G_\rho$.
Along a common sequence $\rho\downarrow0$, the potentials
$u_\rho,v_\rho$ converge to $u,v$ almost everywhere, while
$G_\rho,g_\rho$ converge weakly in $L^2$ to $G,g$, respectively.
The resolvent identities give
\[
 u=(B+\delta)^{-1}(|f|-G),\qquad
 v=(B+\delta)^{-1}(f-g).
\]
The closed convex constraints $0\le G_\rho\le h$ and
$|g_\rho|\le G_\rho$ are weakly closed in the product $L^2$ space;
they pass to the limit, as does $|v_\rho|\le u_\rho$.
At each point where $u>0$, eventually $u_\rho>\rho h$, hence
$G_\rho=h$. Testing weak convergence on finite-measure subsets of
$\{u>0\}$ and using dominated convergence proves $G=h$ there.
Likewise, integrating $\delta u+G$ over finite-measure sets and
passing to the limit in \eqref{eq:regularized-mass}, then exhausting
$X$, proves \eqref{eq:mass}. Thus $u,G,g,v\in L^1$.
Since both right sides of the resolvent identities belong to
$L^1\cap L^2$, consistency puts $u,v$ also in $D(B_1)$.

For two nonnegative pairs, each remainder belongs pointwise to
$h\operatorname{Sign}$ of its potential. Pairing the difference of
their equations with the difference of their potentials, accretivity
and monotonicity leave a lower bound
$\delta\|u_1-u_2\|_2^2$. This proves uniqueness. The first two
claims in \eqref{eq:obstacle-budgets} follow from
\eqref{eq:dominated-bounds} and \eqref{eq:mass}.
On $\{u=0\}$, positivity gives
$t^{-1}(u-P_tu)=-t^{-1}P_tu\le0$. Passing to an almost-everywhere
subsequence of the $L^2$ limit yields $Bu\le0$ there, while
the scalar equation gives $-Bu=G-|f|\le h$.
\end{proof}

The positive set $E=\{u>0\}$ is the only exceptional set needed for
local applications. The inequalities $|v|\le u$ and $|g|\le G$
serve different purposes: the first transfers locality to the complex
potential, while the second controls its remainder.
For nonlocal applications the scalar equation gives
\[
 -Bu=G-|f|,\qquad 0\le-Bu\le G\quad\text{on }E^c.
\]
Keeping this pointwise bound, rather than only $G\le h$, will be
essential in Section~\ref{sec:endpoint}.

\begin{remark}
\label{rem:regularization-parameter}
The parameter $\rho$ allows us to use single-valued contractions
while retaining the full subgradient at zero in the limit.
Indeed, consider $B=0$ on a one-point probability space and
$F=c$ with $0<c<h$. The nonnegative scalar equation
\[
 \delta u+G=c,\qquad G\in h\operatorname{Sign}(u)
\]
forces $u=0$ and $G=c$: if $u>0$, then $G=h>c$.
Thus no fixed single-valued choice for $h\operatorname{Sign}(0)$
can work for every $c\in(0,h)$. The ordinary Banach fixed-point
theorem cannot be applied directly to this multivalued graph.

The regularized maps $\beta_\rho$ and $S_\rho$ avoid this difficulty.
In the same example their solution is
\[
 u_\rho=\frac{\rho c}{1+\rho\delta},\qquad
 G_\rho=\beta_\rho(u_\rho)=\frac{c}{1+\rho\delta},
\]
since $u_\rho<\rho h$. Hence $u_\rho\to0$ while
$G_\rho\to c$, as required. More generally, $S_\rho$ is
nonexpansive and its composition with $Q_\rho$ gives the strict
contractions used above; passing to the limit recovers the
subgradient inclusion.
\end{remark}

\subsection{Comparison with the variational approach}\label{Compar}
For $B=-\Delta$, the shifted scalar equation is the Euler
condition for a convex functional. For $F\ge0$ in $L^1\cap L^2$,
consider on the real space $H^1(\mathbb R^n)\cap L^1(\mathbb R^n)$ the functional
\[
 J_\delta(w)=\tfrac12\|\nabla w\|_2^2+
 \tfrac\delta2\|w\|_2^2+h\|w\|_1-\int Fw.
\]
The decomposition gives $u\ge0$ and $G\in h\,(\partial\phi)(u)$ with
\begin{equation}\label{eq:shifted}
 (-\Delta+\delta)u+G=F.
\end{equation}
Integration by parts and the subgradient inequality yield
\[
 J_\delta(w)-J_\delta(u)
 =\tfrac12\|\nabla(w-u)\|_2^2+
 \tfrac\delta2\|w-u\|_2^2+
 \int(h|w|-h|u|-G(w-u))\ge0.
\]
Thus $u$ is the unique minimizer. Conversely, testing minimality with $u\pm t\varphi$ gives
$|\langle F+\Delta u-\delta u,\varphi\rangle|\le h\|\varphi\|_1$
for $\varphi\in C_c^\infty$. By $L^1$ duality this distribution
is a function $G$ with $\|G\|_\infty\le h$. Differentiation along
$(1+t)u$ gives $\int Gu=h\|u\|_1$, hence
$G\in h\,(\partial\phi)(u)$ almost everywhere. Uniqueness of the minimizer identifies
it with the nonnegative fixed-point solution above.
For bounded, compactly supported $F$, the compact-support
theorem of Br\'ezis \cite[Theorem~2]{BrezisCompact}, applied with
$\beta=h\operatorname{Sign}$, gives a compactly supported
solution of $-\Delta u+G=F$, $G\in h\,(\partial\phi)(u)$. The same
variational identity with $\delta=0$ identifies $u$ as the minimizer of $J_0$.

\section{Endpoint principles}\label{sec:endpoint}

Retain the semigroup assumptions of Section~\ref{sec:decomposition}.
Let
\[
 D:D(B)\longrightarrow L^2(X;\mathcal H)
\]
be complex-linear and suppose that, for some $c\ge0$,
\begin{equation}\label{eq:energy}
 \|Dv\|_2\le c\|Bv\|_2\qquad(v\in D(B)).
\end{equation}
It follows that $R(Bv)=Dv$ defines a bounded map on
$\overline{\operatorname{Ran}B}$. Extend it by zero on $\ker B$;
these spaces are orthogonal complements, as proved below, and
$\|R\|_{2\to2}\le c$. This defines the notation $R=DB^{-1}$
without requiring an inverse of $B$.

\subsection{Factorization and passage to the endpoint}\label{sec:factorization}
\begin{lemma}\label{lem:weak-extension}
Let \(\mathcal K\) be a separable Hilbert space and let
\(\mathcal H\) be a Hilbert target as above. Suppose a linear map
\[
 T:L^1(X;\mathcal K)\cap L^2(X;\mathcal K)
       \longrightarrow L^{1,\infty}(X;\mathcal H)
\]
satisfies \(\|Tf\|_{1,\infty}\le M\|f\|_1\), where \(M<\infty\).
Then \(T\) has a unique continuous linear extension to
\(L^1(X;\mathcal K)\), with
\[
 \|Tf-Tg\|_{1,\infty}\le M\|f-g\|_1
 \qquad(f,g\in L^1(X;\mathcal K)).
\]
\end{lemma}

\begin{proof}
The case \(M=0\) is immediate. Let \(f_j\in L^1\cap L^2\) converge
to \(f\) in \(L^1\), and choose a subsequence such that
\(M\|f_{j_{k+1}}-f_{j_k}\|_1\le2^{-2k}\). Then
\[
 \sum_{k=1}^{\infty}
 \mu\{\|Tf_{j_{k+1}}-Tf_{j_k}\|>2^{-k}\}
 \le\sum_{k=1}^{\infty}2^{-k}<\infty.
\]
Outside a null set the transformed subsequence is Cauchy and
therefore converges to a finite Hilbert-valued function \(F\).
Fatou's lemma for strict level sets gives
\[
 \lambda\mu\{\|Tf_j-F\|>\lambda\}
 \le\liminf_{k\to\infty}
       M\|f_j-f_{j_k}\|_1=M\|f_j-f\|_1.
\]
It also gives \(\|F\|_{1,\infty}\le M\|f\|_1\). Applying the same
argument to two approximating sequences proves independence of
the approximation and the asserted difference estimate. Linearity
follows from linearity on \(L^1\cap L^2\) and uniqueness of limits
in measure. Density proves uniqueness of the continuous extension.
The argument applies pointwise to measurable Hilbert fields and
does not require \(\mu(X)<\infty\).
\end{proof}

We first justify the factorization and the limiting procedure for a
possibly nonsymmetric generator. If $T$ is a contraction on a Hilbert
space and $Tx=x$, then
$\langle T^*x,x\rangle=\|x\|^2$ and $\|T^*x\|\le\|x\|$;
equality in Cauchy--Schwarz gives $T^*x=x$. Applying this also to
$T^*$ shows that their fixed spaces coincide. For the semigroup,
\[
 \ker B=\bigcap_{t>0}\ker(I-P_t)
 =\bigcap_{t>0}\ker(I-P_t^*)=\ker B^*.
\]
Consequently $L^2=\ker B\oplus\overline{\operatorname{Ran}B}$.
The $L^2$ estimate makes $R(Bv)=Dv$ well-defined and bounded;
setting it to zero on $\ker B$ defines $R$ on all of $L^2$.

Accretivity gives, for $v\in D(B)$,
\[
 \|(B+\delta)v\|_2^2
 =\|Bv\|_2^2+2\delta\operatorname{Re}\langle Bv,v\rangle
   +\delta^2\|v\|_2^2
 \ge\|Bv\|_2^2.
\]
Hence
\begin{equation}\label{eq:shifted-transform}
 R_\delta=D(B+\delta)^{-1}
 =RB(B+\delta)^{-1},\qquad
 \|R_\delta\|_{2\to2}\le c.
\end{equation}
Moreover, $\delta(B+\delta)^{-1}$ is the identity on $\ker B$,
and on the range of $B$ it tends strongly to zero, since
\[
 \delta(B+\delta)^{-1}Bz
 =\delta z-\delta^2(B+\delta)^{-1}z\longrightarrow0.
\]
Its norm is at most one, so density gives
$B(B+\delta)^{-1}\to I-\Pi_{\ker B}$ strongly. Thus
$R_\delta f\to Rf$ in $L^2$.

The decomposition also holds for functions with values in a separable Hilbert space.
Let $B$ act componentwise and replace $|v|$ in the comparison bounds by the
pointwise norm. To verify this extension, positivity gives
$\|P_tf\|\le P_t\|f\|$ by testing against a countable dense set of
unit vectors. This also proves $L^1$ contractivity for Hilbert-valued functions.
Componentwise extension preserves the $L^2$ contraction bound;
strong continuity on both spaces follows first for finite-rank
simple functions and then by density. Radial truncation, subgradient monotonicity, and the coupled
fixed-point argument hold in every Hilbert space; the rest of the
proof is unchanged.

Throughout the endpoint proofs, $f\in L^1\cap L^2$ is arbitrary.
For $h,\delta>0$, let $(u,v,G,g)$ be given by
Theorem~\ref{lemma:dominated} for $B$ and $f$, and put $E=\{u>0\}$.
For Hilbert-valued $f$, the scalar equation has right-hand side $\|f\|$.
In every application, Lemma~\ref{lem:weak-extension} gives the same
estimate for every $f\in L^1$.

\subsection{The local estimate}
The simplest application uses the first two bounds in
\eqref{eq:obstacle-budgets}. Suppose $Dv=0$ almost everywhere on
$\{v=0\}$. Since $v=0$ on $E^c$,
\[
 R_\delta f=Dv+R_\delta g,\qquad
 \lambda\mu\{\|R_\delta f\|>\lambda\}
 \le\left(\frac\lambda h+\frac{c^2h}\lambda\right)\|f\|_1.
\]
Indeed, $Dv=0$ off $E$, and Chebyshev's inequality applies there
to $R_\delta g$. Choosing $h=\lambda/c$ when $c>0$ and using
the preceding limit and extension argument gives
\[
 \|DB^{-1}f\|_{1,\infty}\le2c\|f\|_1.
\]
The case $c=0$ is immediate. We next retain the off-support term
and center the $L^2$ estimate.
\subsection{Centered estimates and quadratic cancellation}\label{sec:quadratic}

In the application below, $r>0$ and $h=\lambda/r$.
Since $G=h$ on $E=\{u>0\}$, the function $q=rG$ equals $\lambda$ there.

\begin{lemma}\label{lem:centered-quadratic}
Let \(z,w\) be measurable Hilbert-valued functions, let \(E\subset X\)
be measurable, and suppose
\[
 0\le q\le\lambda,\qquad q=\lambda\ \text{on }E,\qquad
 \|z\|\le q\ \text{on }E^c,
\]
where \(q\) is measurable and \(\lambda>0\). Then
\begin{equation}\label{eq:levy-majorant}
 \lambda^2\mathbf1_{\{\|z+w\|>\lambda\}}
 \le\|w\|^2+2\lambda q-q^2.
\end{equation}
If \(w\in L^2\) and \(q\in L^1\cap L^2\), then
\begin{equation}\label{eq:centered-integrated}
 \lambda^2\mu\{\|z+w\|>\lambda\}
 \le\|w\|_2^2+2\lambda\|q\|_1-\|q\|_2^2.
\end{equation}
\end{lemma}

\begin{proof}
On \(E\), the right side of \eqref{eq:levy-majorant} is
\(\|w\|^2+\lambda^2\). On
\(E^c\cap\{\|z+w\|>\lambda\}\),
\[
 \|w\|>\lambda-q,\qquad
 \|w\|^2+2\lambda q-q^2>
       (\lambda-q)^2+2\lambda q-q^2=\lambda^2.
\]
Elsewhere the left side is zero and the right side is nonnegative.
Integration proves \eqref{eq:centered-integrated}.
\end{proof}

\begin{theorem}\label{thm:centered}
Retain the semigroup assumptions of
Section~\ref{sec:decomposition}, and let \(\mathcal K\) be a separable
Hilbert space. Let \(B\) act componentwise on \(L^2(X;\mathcal K)\),
and denote the domain of this realization by \(D(B;\mathcal K)\). Let
\[
 D:D(B;\mathcal K)\longrightarrow L^2(X;\mathcal H)
\]
be real-linear in the real case and complex-linear in the complex
case, and satisfy \(\|Dv\|_2\le c\|Bv\|_2\). Define
\[
 R=DB^{-1},\qquad R_\delta=D(B+\delta)^{-1}
\]
by the preceding factorization, with \(R=0\) on \(\ker B\).
Let \(C\) be multiplication by a measurable family of bounded
linear maps from \(\mathcal K\) to the Hilbert target, and suppose
that, for some \(r\ge0\),
\begin{equation}\label{eq:centered-l2}
 \mathop{\mathrm{ess\,sup}}_{x\in X}\|C(x)\|\le r,\qquad
 \sup_{\delta>0}\|R_\delta-C\|_{2\to2}\le r.
\end{equation}
Assume also that
\begin{equation}\label{eq:centered-domination}
 \mathbf1_{\{u=0\}}\|(D-CB)v\|
 \le r\,\mathbf1_{\{u=0\}}(-Bu)
\end{equation}
whenever \(u\in D(B_1)\cap D(B)\) is nonnegative,
\(\mu\{u>0\}<\infty\), and
\(v\in D(B;\mathcal K)\) satisfies \(\|v\|_{\mathcal K}\le u\).
It suffices to verify \eqref{eq:centered-domination} for the
potentials furnished by the dominated decomposition.
Then \(R\) has a unique continuous linear extension to
\(L^1(X;\mathcal K)\), and
\begin{equation}\label{eq:centered-weak}
 \|Rf\|_{L^{1,\infty}(X;\mathcal H)}
 \le2r\|f\|_{L^1(X;\mathcal K)}.
\end{equation}
The target may be a measurable field of separable Hilbert spaces;
the bounds on \(C(x)\) and all pointwise norms are interpreted in
the corresponding fibers.
\end{theorem}

\begin{proof}
If \(r=0\), then \(R_\delta=0\) and its strong \(L^2\) limit is zero.
For \(r>0\), take \(h=\lambda/r\) and set
\[
 z=Dv+Cg,\qquad w=(R_\delta-C)g,\qquad q=rG.
\]
Then \(R_\delta f=z+w\), \(0\le q\le\lambda\), and
\(q=\lambda\) on \(E\). On \(E^c\), one has \(u=v=0\) and
\[
 -Bu=G-\|f\|_{\mathcal K},\qquad
 z=Cf+(D-CB)v.
\]
Consequently,
\[
 \|z\|\le r\|f\|_{\mathcal K}+r(-Bu)=rG=q.
\]
Lemma~\ref{lem:centered-quadratic} and \eqref{eq:centered-l2}
therefore give
\begin{align}
 \lambda^2\mu\{\|R_\delta f\|>\lambda\}
 &\le\|(R_\delta-C)g\|_2^2
       +2\lambda r\|G\|_1-r^2\|G\|_2^2\notag\\
 &\le r^2\bigl(\|g\|_2^2-\|G\|_2^2\bigr)
       +2\lambda r\|G\|_1\notag\\
 &\le2\lambda r\|f\|_1.
 \label{eq:centered-cancellation}
\end{align}
For Hilbert-valued \(f\), the factorization argument gives
\(R_\delta f\to Rf\) in \(L^2\). Fatou's lemma along an
almost-everywhere convergent subsequence proves
\eqref{eq:centered-weak} on \(L^1\cap L^2\).
Lemma~\ref{lem:weak-extension} completes the proof.
\end{proof}

\subsection{Domination and enlarged exceptional sets}
Setting $C=0$ in the centered estimate gives part~\textup{(i)} below.
\begin{theorem}\label{thm:main}
Assume \eqref{eq:energy}. In each of the following conditions, $u$
ranges over nonnegative functions in $D(B_1)\cap D(B)$ with
$\mu\{u>0\}<\infty$, and $v$ ranges over $D(B)$ with $|v|\le u$.

\smallskip\noindent
\textup{(i)} Suppose that, for some $\eta\ge0$,
\begin{equation}\label{eq:levy-pointwise-propagation}
 \mathbf1_{\{u=0\}}\|Dv\|
 \le\eta\,\mathbf1_{\{u=0\}}(-Bu)
 \quad\text{almost everywhere}.
\end{equation}
Then $R$ extends uniquely from $L^1\cap L^2$ to a continuous
linear map $L^1\to L^{1,\infty}(X;\mathcal H)$ and
\begin{equation}\label{eq:levy-cap-bound}
 \|Rf\|_{1,\infty}\le2\max\{c,\eta\}\|f\|_1.
\end{equation}

\smallskip\noindent
\textup{(ii)} Alternatively, suppose that $K>0$ and $\eta\ge0$
satisfy
\begin{equation}\label{eq:localization}
 \mu\left\{\|Dv\|>
       \eta\mathbf1_{\{u=0\}}(-Bu)\right\}
 \le K\mu\{u>0\}.
\end{equation}
Then the same extension conclusion holds, with
\begin{equation}\label{eq:mainbound}
 \|Rf\|_{1,\infty}\le
 \inf_{\substack{t>0\\\eta t<1}}
 \left\{\frac Kt+\frac{c^2t}{(1-\eta t)^2}\right\}\|f\|_1.
\end{equation}
In particular, if $\eta=0$ the coefficient is $2c\sqrt K$.
\end{theorem}

By the positivity argument in the proof of Theorem~\ref{lemma:dominated},
$-Bu\ge0$ on $\{u=0\}$.
Outside a set of measure at most $K\mu\{u>0\}$, \eqref{eq:localization}
bounds $\|Dv\|$ by $\eta$ times $\mathbf1_{\{u=0\}}(-Bu)$.
When $\eta=0$, the hypothesis follows from
the simpler support condition
\begin{equation}\label{eq:support-only}
 \mu\{\|Dv\|>0\}\le K\mu\{v\ne0\}\qquad(v\in D(B)).
\end{equation}
For local gradients $K=1$; finite reflections enlarge the support.
For the finite jump operators in \eqref{eq:levy-jump-operators}
with $|\phi|\le1$, \eqref{eq:levy-offsupport} gives \eqref{eq:localization}
with $K=\eta=1$.

\begin{proof}
For part~\textup{(i)}, apply Theorem~\ref{thm:centered} with $C=0$
and $r=\max\{c,\eta\}$.
By the $L^2$ bound \eqref{eq:shifted-transform},
$\|R_\delta\|_{2\to2}\le c\le r$.
For part~\textup{(ii)}, set
$F=\{\|Dv\|>\eta\mathbf1_{\{u=0\}}(-Bu)\}$.
The localization hypothesis and the decomposition give
\[
 R_\delta f=Dv+R_\delta g,\qquad
 \mu(F)\le\frac{K\|f\|_1}{h},\qquad
 \|g\|_2^2\le h\|f\|_1.
\]
On $F^c$ we have $\|Dv\|\le\eta\mathbf1_{\{u=0\}}(-Bu)\le\eta h$.
Therefore, whenever $\eta h<\lambda$,
\begin{align*}
 \lambda\mu\{\|R_\delta f\|>\lambda\}
 &\le\lambda\mu(F)
       +\frac{\lambda}{(\lambda-\eta h)^2}\|R_\delta g\|_2^2\\
 &\le\left(\frac{K\lambda}{h}
       +\frac{c^2\lambda h}{(\lambda-\eta h)^2}\right)\|f\|_1.
\end{align*}
Take $h=t\lambda$, then let $\delta\downarrow0$ along an
almost-everywhere convergent subsequence. Fatou's lemma for strict
level sets gives \eqref{eq:mainbound}. For $\eta=0$, minimizing $K/t+c^2t$ gives $2c\sqrt K$.

Lemma~\ref{lem:weak-extension} gives the unique continuous
extension to \(L^1\), with the same coefficient.
\end{proof}

\begin{remark}\label{remark:scope}
The shift is removed only from the bounded linear operators
$R_\delta$. The nonlinear potentials need not converge as
$\delta\downarrow0$. No spectral gap, conservativity, symmetry, or
finite-dimensional geometry is used. An $L^2$ bound alone does not imply a weak-type $(1,1)$ bound. In both parts it suffices to verify the hypothesis for
the pairs $(u,v)$ furnished by Theorem~\ref{lemma:dominated}.
Both alternatives hold for Hilbert-valued functions. Apply the
componentwise extension and dominated decomposition described in
Subsection~\ref{sec:factorization}, replacing moduli by Hilbert norms.
\end{remark}

\subsection{Local second-order operators}\label{sec:local-centered}

\begin{lemma}\label{lem:second-locality}
Let \(\mathcal K\) be a finite-dimensional real or complex Hilbert
space. For \(v\in W^{2,2}(\mathbb R^n;\mathcal K)\),
\[
 \mathbf1_{\{v=0\}}\nabla v=0,\qquad
 \mathbf1_{\{v=0\}}\nabla^2v=0
 \quad\text{almost everywhere}.
\]
\end{lemma}

\begin{proof}
For real \(w\in W^{1,2}\), choose
\(\chi\in C_c^\infty(\mathbb R)\), with \(0\le\chi\le1\),
\(\chi=1\) on \([-1,1]\), and \(\chi=0\) outside \([-2,2]\).
Set \(\Phi_\varepsilon(t)=\int_0^t\chi(s/\varepsilon)\,ds\).
The Sobolev chain rule gives
\begin{align*}
 |\Phi_\varepsilon(w)|&\le|w|,
 &\Phi_\varepsilon(w)&\longrightarrow0\quad\text{in }L^2,\\
 \nabla\Phi_\varepsilon(w)&=\chi(w/\varepsilon)\nabla w,
 &\nabla\Phi_\varepsilon(w)&\longrightarrow
 \mathbf1_{\{w=0\}}\nabla w\quad\text{in }L^2.
\end{align*}
Closedness of the weak derivative yields
\(\mathbf1_{\{w=0\}}\nabla w=0\).
Apply this to each real coordinate of \(v\) and then to its first
derivatives. The latter belong to \(W^{1,2}\) and vanish almost
everywhere on \(\{v=0\}\), so their derivatives vanish there as well.
\end{proof}

\begin{theorem}\label{thm:local-centered}
Let \(\mathcal K,\mathcal H\) be finite-dimensional real or complex
Hilbert spaces over the same field. Let
\[
 D:W^{2,2}(\mathbb R^n;\mathcal K)
       \longrightarrow L^2(\mathbb R^n;\mathcal H)
\]
be a homogeneous constant-coefficient differential operator of
order two. Write \(T=D(-\Delta)^{-1}\), with operator-valued
Fourier symbol \(m(\xi):\mathcal K\to\mathcal H\). If
\(C\in\mathcal L(\mathcal K,\mathcal H)\) and \(r\ge0\) satisfy
\begin{equation}\label{eq:local-centered-ball}
 \|C\|\le r,\qquad
 \sup_{\xi\ne0}\|m(\xi)-C\|\le r,
\end{equation}
then \(T\) extends uniquely to a continuous linear map
\(L^1(\mathbb R^n;\mathcal K)\to
L^{1,\infty}(\mathbb R^n;\mathcal H)\), with
\begin{equation}\label{eq:local-centered-weak}
 \|Tf\|_{1,\infty}\le2r\|f\|_1.
\end{equation}
\end{theorem}

\begin{proof}
The case \(r=0\) is immediate. Let \(B=-\Delta\) and
\(T_\delta=D(-\Delta+\delta)^{-1}\). Since
\(\|m(\xi)\|\le2r\), Plancherel gives
\(\|Dv\|_2\le2r\|\Delta v\|_2\).
For \(t=|\xi|^2/(|\xi|^2+\delta)\in[0,1]\),
\[
 \|tm(\xi)-C\|
 \le t\|m(\xi)-C\|+(1-t)\|C\|\le r,
\]
so \(\|T_\delta-C\|_{2\to2}\le r\). If
\(\|v\|_{\mathcal K}\le u\), then \(v=0\) on \(\{u=0\}\), and
Lemma~\ref{lem:second-locality} gives
\[
 \mathbf1_{\{u=0\}}Dv
 =\mathbf1_{\{u=0\}}Bv=0.
\]
The hypotheses of Theorem~\ref{thm:centered} hold, and
\eqref{eq:local-centered-weak} follows.
\end{proof}

\section{Sharp second-order estimates}\label{new:sec:complex}

Let $A=A^T\in\mathbb C^{n\times n}$, and put
\begin{align}
 D_A&=-\sum_{j,k=1}^n A_{jk}\partial_j\partial_k,
 &T_A&=D_A(-\Delta)^{-1},\notag\\
 T_A(-\Delta u)&=D_Au,
 &&u\in C_c^\infty(\mathbb R^n;\mathbb C).
 \label{new:eq:complex-identity}
\end{align}
If $c$ is the center of the smallest disk containing $\{0\}\cup W_A$,
then
\begin{align}
 |c|&\le r_A,
 &\sup_{\xi\ne0}|m_A(\xi)-c|&\le r_A,\notag\\
 \|T_Af\|_{1,\infty}&\le2r_A\|f\|_1,
 &&f\in L^1(\mathbb R^n;\mathbb C),
 \label{new:cx:upper}
\end{align}
by Theorem~\ref{thm:local-centered}. We prove the reverse inequality
using finite martingales and smooth compactly supported potentials.
Burkholder \cite[Theorem~2.3, pp.~86--87]{Burkholder1988} proved the
sharp maximal weak-type $(1,1)$ inequality with coefficient $2$
for Hilbert-valued differentially subordinate martingales; in
particular, it bounds every terminal value. For the strong $L^p$ relation
between real even homogeneous multipliers and martingale transforms,
see \cite{BOspectral,GMS}. The use of Hessian laminates to obtain sharp lower bounds for
second-order Riesz transforms is developed in \cite{BSV};
see also \cite[Section~4]{OsekowskiSharp2014} for applications
to weak-type inequalities. We give the finite realization
needed here for complex-valued potentials in arbitrary dimension.
This realization is also used in Appendix~\ref{app:hessian-sharpness}
to prove sharpness of the full Hilbert--Schmidt Hessian bound
in dimensions two and three.


%

\subsection{Finite martingales and smooth potentials}

\begin{lemma}\label{new:lem:realization}
Let $(\Omega,\mathcal F,\mathbb P)$ be a finite probability space with
filtration $(\mathcal F_k)_{k=0}^N$, where $\mathcal F_0$ is trivial.
Suppose $M_0=0$ and
\begin{align}
 M_k-M_{k-1}&=d_k\theta_k\theta_k^T,
 &\mathbb E(d_k\mid\mathcal F_{k-1})&=0,
 \label{new:cx:matrix-increments}
\end{align}
where $d_k$ is complex and $\mathcal F_k$-measurable, and
$\theta_k$ is $\mathcal F_{k-1}$-measurable with values in
$S^{n-1}\subset\mathbb R^n$.
Enumerate the atoms of $\mathcal F_N$ of positive probability as
$A_\ell$, and write $p_\ell=\mathbb P(A_\ell)>0$ and
$M^{(\ell)}=M_N|_{A_\ell}$.
There exist $u_j\in C_c^\infty(Q;\mathbb C)$,
$Q=(0,1)^n$, and pairwise disjoint open sets $E_{\ell,j}\subset Q$
such that
\begin{align}
 \nabla^2u_j&=M^{(\ell)}\quad\text{on }E_{\ell,j},
 &|E_{\ell,j}|&\longrightarrow p_\ell,
 \label{new:cx:realized-atoms}\\
 \left|Q\setminus\bigcup_\ell E_{\ell,j}\right|&\longrightarrow0,
 &\sup_j\|\nabla^2u_j\|_{L^\infty(Q)}&<\infty.
 \label{new:cx:realization-bound}
\end{align}
If all $d_k$ are real, the potentials $u_j$ may be chosen real.
\end{lemma}

\begin{proof}
We first describe the construction for one conditional splitting.
Let $\alpha_s>0$ and $d_s\in\mathbb C$ satisfy
\[
 \sum_s\alpha_s=1,
 \qquad
 \sum_s\alpha_sd_s=0.
\]
Partition $\mathbb R/\mathbb Z$ into intervals of lengths $\alpha_s$,
and let $w=d_s$ on the $s$th interval. Since $w$ has mean zero,
there is a periodic $\phi\in C^{1,1}(\mathbb R/\mathbb Z;\mathbb C)$
with $\phi''=w$ almost everywhere. Periodic mollification gives
smooth functions $\phi_\sigma$ and disjoint open intervals
$I_{s,\sigma}$ such that
\[
 \|\phi_\sigma''\|_\infty\le\max_s|d_s|,
 \qquad
 \phi_\sigma''=d_s \ \text{on }I_{s,\sigma},
 \qquad
 |I_{s,\sigma}|\longrightarrow\alpha_s.
\]
Intervals corresponding to equal values of $d_s$ keep their
separate labels.

Suppose a smooth potential has Hessian $M$ on a cube $V$, and let
$\theta\in S^{n-1}$ be the direction of the splitting. Choose a
concentric cube $V'\Subset V$ and $\chi\in C_c^\infty(V)$ with
$0\le\chi\le1$ and $\chi=1$ on $V'$. Set
\[
 q_\varepsilon(x)
   =\varepsilon^2\chi(x)
      \phi_\sigma(\theta\cdot x/\varepsilon).
\]
For fixed $\chi$ and $\sigma$, differentiation gives, uniformly in $x$,
\[
 \nabla^2q_\varepsilon
   =\chi(x)\phi_\sigma''(\theta\cdot x/\varepsilon)
       \theta\theta^T+O(\varepsilon).
\]
On the disjoint open sets
\[
 A_{s,\varepsilon}
   =\{x\in V':
       \theta\cdot x/\varepsilon\bmod1\in I_{s,\sigma}\},
\]
the Hessian increment is exactly $d_s\theta\theta^T$. Moreover,
\[
 |A_{s,\varepsilon}|
   \longrightarrow |V'|\,|I_{s,\sigma}|
   \qquad(\varepsilon\downarrow0).
\]
This follows by integrating along lines parallel to $\theta$:
on each section, the incomplete periods have total length at most
$2\varepsilon$. Taking $|V\setminus V'|$ small, then $\sigma$ small,
and finally $\varepsilon$ small, we therefore obtain the prescribed
proportions with arbitrarily small error, while
\[
 \|\nabla^2q_\varepsilon\|_\infty\le\max_s|d_s|+1.
\]

Starting with the zero potential on $Q$, apply this construction
successively to the splittings of the filtration. At each level,
cover all but an arbitrarily small part of each labelled open
region by finitely many cubes with disjoint interiors and closures
contained in that region. In each cube, use the conditional
probabilities, increments, and direction of the corresponding
filtration atom, and label the resulting open subsets by its
children. Thus the Hessian has the required value on every
labelled region.

For each accuracy parameter, all covers and sums are finite, so
the resulting potential is smooth and compactly supported in $Q$.
There are only finitely many levels and atoms. Choosing the
proportion errors and discarded measures to tend to zero gives
$u_j\in C_c^\infty(Q;\mathbb C)$ and the sets $E_{\ell,j}$ with
\eqref{new:cx:realized-atoms}. Their disjointness and
$\sum_\ell p_\ell=1$ imply that the discarded measure tends to zero.
At each point, at most one perturbation from each level contributes,
so
\[
 \|\nabla^2u_j\|_\infty
   \le \sum_{k=1}^N\bigl(\max_\Omega|d_k|+1\bigr),
\]
independently of $j$. This proves
\eqref{new:cx:realization-bound}.
If all increments are real, the construction uses only real
functions.
\end{proof}

For the potentials in Lemma~\ref{new:lem:realization},
the negative trace of the Hessian gives $-\Delta u$, and contraction
with $-A$ gives $D_Au$.

\begin{proposition}\label{new:prop:finite-lower}
Let $(F_k)_{k=0}^N$ be a complex martingale on a finite filtered
probability space with trivial $\mathcal F_0$, with $F_0=0$, and let
$a_k$ be predictable with values
in $W_A$. Set
\begin{align}
 dF_k&=F_k-F_{k-1},
 &G_0&=0,
 &G_k&=\sum_{s=1}^k a_s dF_s.
 \label{new:cx:martingale-transform}
\end{align}
If $\mathbb E|F_N|>0$, then, for every $\lambda>0$,
\begin{align}
 \sup_{\substack{u\in C_c^\infty(Q;\mathbb C)\\\Delta u\ne0}}
 \frac{\|D_Au\|_{1,\infty}}{\|\Delta u\|_1}
 &\ge\frac{\lambda\,\mathbb P(|G_N|>\lambda)}{\mathbb E|F_N|}.
 \label{new:cx:finite-lower}
\end{align}
\end{proposition}

\begin{proof}
On each atom of $\mathcal F_{k-1}$ choose
$\theta_k\in S^{n-1}$ with $\theta_k^TA\theta_k=a_k$, and set
\[
 M_k=-\sum_{s=1}^k dF_s\,\theta_s\theta_s^T.
\]
Then $M$ satisfies Lemma~\ref{new:lem:realization}, and
\[
 -\operatorname{tr}M_N=F_N,
 \qquad
 -\sum_{r,s}A_{rs}(M_N)_{rs}=G_N.
\]
The last contraction involves no complex conjugation.

Let $u_j$ and $E_{\ell,j}$ be supplied by that lemma, and
denote the values of $F_N,G_N$ on the $\ell$th terminal
atom by $F^{(\ell)},G^{(\ell)}$. On $E_{\ell,j}$,
\[
 -\Delta u_j=F^{(\ell)},\qquad D_Au_j=G^{(\ell)}.
\]
The convergence $|E_{\ell,j}|\to p_\ell$ and the uniform
Hessian bound on the discarded sets therefore give
\[
 \|\Delta u_j\|_1\longrightarrow\mathbb E|F_N|,
 \qquad
 \liminf_{j\to\infty}
 |\{x:|D_Au_j(x)|>\lambda\}|
 \ge\mathbb P(|G_N|>\lambda).
\]
Since $\mathbb E|F_N|>0$, taking the quotient proves
\eqref{new:cx:finite-lower}.
\end{proof}

\subsection{One or two symbol values}

\begin{proposition}\label{new:cx:two-values}
For all $a,b\in W_A$,
\begin{align}
 \sup_{\substack{u\in C_c^\infty(Q;\mathbb C)\\\Delta u\ne0}}
 \frac{\|D_Au\|_{1,\infty}}{\|\Delta u\|_1}
 &\ge2\operatorname{rad}\{0,a,b\}.
 \label{new:cx:two-value-bound}
\end{align}
\end{proposition}
\begin{proof}
We use Proposition~\ref{new:prop:finite-lower}.
The one-step martingale $(F_1,G_1)=\pm(1,a)$, with equal
probabilities, gives the lower bound $|a|$; similarly we obtain
$|b|$. To obtain $|a-b|$, on the positive branch let $F_2$
equal $0$ or $\tau^{-1}$ with probabilities $1-\tau$ and
$\tau$, respectively, and use the negative distribution on
the negative branch. Set
\[
 G_2=G_1+b(F_2-F_1).
\]
Then $\mathbb E|F_2|=1$, and $|G_2|=|a-b|$ with probability
at least $1-\tau$. Letting $\tau\downarrow0$ gives the lower
bound $|a-b|$. These three bounds prove the assertion whenever
the smallest containing disk has a diameter joining two of
the points $0,a,b$.

Otherwise $0,a,b$ form an acute triangle. Put
\[
 \alpha=|a|,\qquad \beta=|b|,\qquad
 q=\frac{\operatorname{Re}(a\overline b)}{\alpha\beta},
 \qquad s=\sqrt{1-q^2},\qquad d=|a-b|.
\]
Acuteness gives $0<q<1$, $\alpha>\beta q$, and
$\beta>\alpha q$. Thus we may choose $t\in(0,\pi/2)$ with
\[
 \sin^2t=\frac{\beta(\beta-\alpha q)}{d^2},
 \qquad
 \cos^2t=\frac{\alpha(\alpha-\beta q)}{d^2}.
\]
Set
\[
 x=\frac{\cos t}{a},
 \qquad F_\pm=x\pm\frac{i\sin t}{b}.
\]
Start with $(F_1,G_1)=\pm(x,ax)$ with equal probabilities.
On the positive branch take $(F_2,G_2)=(F_\pm,e^{\pm it})$
with equal probabilities; on the negative branch take their
negatives. Since
\[
 \frac{F_++F_-}{2}=x,\qquad
 \frac{e^{it}+e^{-it}}2=ax,\qquad
 e^{\pm it}-ax=b(F_\pm-x),
\]
these are martingales with successive transform coefficients
$a,b$, and $|G_2|=1$.

The choice of $t$ gives
\[
 |F_+F_-|=\frac{q}{\alpha\beta},
 \qquad
 |F_+|^2+|F_-|^2
   =\frac{4s^2}{d^2}-\frac{2q}{\alpha\beta}.
\]
Consequently,
\[
 \mathbb E|F_2|
 =\frac{|F_+|+|F_-|}{2}=\frac{s}{d}.
\]
Applying Proposition~\ref{new:prop:finite-lower} at levels
$\lambda\uparrow1$ gives the lower bound
\[
 \frac{d}{s}=2\operatorname{rad}\{0,a,b\},
\]
as required.
\end{proof}

\subsection{Three symbol values}

\begin{lemma}\label{new:cx:three-unit-values}
Let $\zeta_1,\zeta_2,\zeta_3$ be distinct points of the unit circle
such that
\begin{align}
 0&\in\operatorname{int}\operatorname{conv}
                       \{\zeta_1,\zeta_2,\zeta_3\}.
 \label{new:cx:interior-condition}
\end{align}
For every $L\ge2$ there are complex martingales
$(F_k,H_k)_{k=0}^3$ on a finite filtered probability space with
trivial initial sigma-field, starting at $(0,0)$, such that
\begin{align}
 H_k-H_{k-1}&=\eta_k(F_k-F_{k-1}),
 &\eta_k&\in\{\zeta_1,\zeta_2,\zeta_3\},\notag\\
 \mathbb E|F_3|&=\frac12,
 \label{new:cx:three-mass}
\end{align}
where each $\eta_k$ is predictable. The terminal pair takes at most twelve values, each of one of the forms
\begin{align}
 (F_3,H_3)&=(0,-\zeta_j e)
 \quad\text{or}\quad(Le,(L-1)\zeta_j e),
 &|e|&=1.
 \label{new:cx:three-terminal-values}
\end{align}
\end{lemma}
\begin{proof}
We first arrange middle states $(te,-\eta(1-t)e)$, with $|e|=1$,
so that the last step gives $|H_3|=1$ when $F_3=0$
and the conditional mean of $|F_3|$ at that state is $t$.
After rotation, conjugation, and relabelling, the coefficients are
\[
 1,\qquad a=e^{2i\theta},\qquad b=e^{-2i\phi},
 \qquad
 0<\phi\le\theta<\frac{\pi}{2},
 \qquad \theta+\phi>\frac{\pi}{2}.
\]
The angle conditions follow from
$0\in\operatorname{int}\operatorname{conv}\{1,a,b\}$.
Put
\[
 x=\frac{\cos\phi}{2\sin\theta},\qquad
 w=(a-1)x,\qquad
 \kappa=-\frac{\cos\phi\cos(\theta+\phi)}{\cos\theta}>0,
\]
and define
\[
 t_0=\frac12,\qquad
 t_\pm=\frac12\left(1\pm
       \sqrt{1-\frac{\sin^2\phi}{\sin^2\theta}}\right).
\]
Thus $0<t_j<1$ and $t_++t_-=1$. Set
\[
 z_0=-\frac{w}{1+b},\qquad
 z_\pm=-\frac{t_\pm w}{a(1-t_\pm)+t_\pm},
 \qquad
 \omega_0=b,\quad \omega_\pm=a.
\]
Since $|w|=\cos\phi$ and
\[
 |a(1-t_\pm)+t_\pm|^2
 =1-4\sin^2\theta\,t_\pm(1-t_\pm)
 =\cos^2\phi,
\]
the denominators are nonzero, and direct substitution gives
\[
 |z_j|=t_j,\qquad
 z_j+w=-\omega_j(1-t_j)\frac{z_j}{t_j}.
\]
Writing $Z=(z_++z_-)/2$, the same formulas yield
\[
 Z-x=-\frac{x(1+a)}{2|w|^2},
 \qquad
 z_0-x=-\frac{x(a+b)}{1+b}=-\kappa(Z-x).
\]
Consequently, the probabilities
\[
 p_0=\frac1{1+\kappa},\qquad
 p_+=p_-=\frac{\kappa}{2(1+\kappa)}
\]
satisfy
\[
 \sum_jp_jz_j=x,\qquad
 \sum_jp_j(z_j+w)=ax,\qquad
 \sum_jp_jt_j=\frac12.
\]

Start with $(F_1,H_1)=\pm(x,ax)$ with equal probabilities.
On the positive branch take
$(F_2,H_2)=(z_j,z_j+w)$ with probabilities $p_j$;
on the negative branch take their negatives.
The displayed barycentre identities show that these are
martingales, with first transform coefficient $a$ and second
coefficient $1$.

Each middle state has the form
\[
 (F_2,H_2)=(t_je,-\omega_j(1-t_j)e),\qquad |e|=1.
\]
On this atom the third coefficient is $\eta_3=\omega_j$. From this state take
\[
 (F_3,H_3)=
 \begin{cases}
 (0,-\omega_je),&\text{with probability }1-t_j/L,\\
 (Le,(L-1)\omega_je),&\text{with probability }t_j/L.
 \end{cases}
\]
This distribution has mean $(F_2,H_2)$ and satisfies
$H_3-H_2=\omega_j(F_3-F_2)$. At this state
$\mathbb E(|F_3|\mid\mathcal F_2)=t_j$, so
\[
 \mathbb E|F_3|=\sum_jp_jt_j=\frac12.
\]
The terminal values have the required forms, and there are at
most $2\cdot3\cdot2=12$ terminal atoms. Undoing the initial
rotation and conjugation completes the proof.
\end{proof}

\begin{proposition}\label{new:cx:three-values}
Suppose $z_1,z_2,z_3\in W_A\setminus\{0\}$ satisfy
\begin{align}
 |z_j-c|&=r>0,
 &c&\in\operatorname{int}\operatorname{conv}\{z_1,z_2,z_3\}.
 \label{new:cx:three-contact-hypothesis}
\end{align}
Then
\begin{align}
 \sup_{\substack{u\in C_c^\infty(Q;\mathbb C)\\\Delta u\ne0}}
 \frac{\|D_Au\|_{1,\infty}}{\|\Delta u\|_1}
 &\ge2r.
 \label{new:cx:three-value-bound}
\end{align}
\end{proposition}

\begin{proof}
Put
\begin{align}
 \zeta_j&=\frac{z_j-c}{r},
 &d&=\min_{1\le j\le3}|z_j|>0,
 &L&\ge\max\left\{2,\frac{2r}{d}\right\}.
 \label{new:cx:translation-parameters}
\end{align}
Apply Lemma~\ref{new:cx:three-unit-values} and set $G_k=cF_k+rH_k$.
An increment with coefficient $\zeta_j$ now has coefficient
$c+r\zeta_j=z_j\in W_A$. For the two terminal forms,
\begin{align}
 F_3=0&\quad\Longrightarrow\quad |G_3|=r,\notag\\
 F_3=Le&\quad\Longrightarrow\quad
 G_3=(Lc+r(L-1)\zeta_j)e=(Lz_j-r\zeta_j)e,\notag\\
 |G_3|&\ge L|z_j|-r\ge Ld-r\ge r.
 \label{new:cx:translated-moduli}
\end{align}
Thus, for every $0<\lambda<r$,
\begin{align}
 \frac{\lambda\,\mathbb P(|G_3|>\lambda)}{\mathbb E|F_3|}
 &=2\lambda.
 \label{new:cx:three-quotient}
\end{align}
Proposition~\ref{new:prop:finite-lower} and $\lambda\uparrow r$ complete
the proof.
\end{proof}

\subsection{The smallest containing disk}

\begin{lemma}\label{new:cx:contact-points}
Let $K\subset\mathbb C$ be compact and nonempty, and let its smallest
containing disk have center $c$ and radius $r>0$. There are either two
points of $K$ forming a diameter, or three points of $K$ forming a
triangle with $c$ in its interior, all lying on the boundary of this
disk. The selected points have smallest containing disk of radius $r$.
\end{lemma}

\begin{proof}
Let $S=\{z\in K:|z-c|=r\}$ be the contact set. Then
$c\in\operatorname{conv}S$: otherwise strict separation
provides a direction in which a small displacement of $c$
decreases all contact distances. By compactness, it also
decreases the maximum distance to $K$, contradicting minimality.

By Carath\'eodory's theorem, choose a representation
\[
 c=\sum_{j=1}^m p_jz_j,\qquad
 z_j\in S,\quad p_j>0,\quad \sum_jp_j=1,\quad m\le3,
\]
with $m$ minimal. Since $r>0$, we have $m\ge2$.
If $m=2$, the two points are antipodal about $c$.
If $m=3$, minimality implies that the points are noncollinear,
and their positive weights place $c$ in the interior of
their triangle.

Finally, for every $q\in\mathbb C$,
\[
 \sum_{j=1}^m p_j|z_j-q|^2=r^2+|c-q|^2\ge r^2.
\]
Thus no disk of radius less than $r$ contains the selected points.
\end{proof}

\begin{proof}[Proof of Theorem~\ref{thm:complex}]
By \eqref{new:cx:upper} and \eqref{new:eq:complex-identity},
\begin{align}
 \sup_{\substack{u\in C_c^\infty(Q;\mathbb C)\\\Delta u\ne0}}
 \frac{\|D_Au\|_{1,\infty}}{\|\Delta u\|_1}
 &\le\|T_A\|_{L^1\to L^{1,\infty}}\le2r_A.
 \label{new:cx:upper-chain}
\end{align}
The case $r_A=0$ is immediate. Apply Lemma~\ref{new:cx:contact-points}
to $K=\{0\}\cup W_A$.
If two contact points form a diameter, the lower bounds $|a|$ and
$|a-b|$ in Proposition~\ref{new:cx:two-values} give $2r_A$, according as
one contact point is zero or both belong to $W_A$.
If three contact points are needed and one is zero, the other two
are $a,b\in W_A$ and
\begin{align*}
 \operatorname{rad}\{0,a,b\}&=r_A;
\end{align*}
Proposition~\ref{new:cx:two-values} again gives $2r_A$.
If all three contact points are nonzero, Proposition~\ref{new:cx:three-values}
gives the same bound. Therefore
\begin{align}
 \sup_{\substack{u\in C_c^\infty(Q;\mathbb C)\\\Delta u\ne0}}
 \frac{\|D_Au\|_{1,\infty}}{\|\Delta u\|_1}
 &=\|T_A\|_{L^1(\mathbb R^n;\mathbb C)\to L^{1,\infty}}
  =2r_A.
 \label{new:cx:exact-norm}
\end{align}
Each $f=-\Delta u$ is smooth and compactly supported, and
$\int_{\mathbb R^n}f=0$. The extension and its uniqueness follow from
Theorem~\ref{thm:local-centered}.
\end{proof}

\subsection{Real-symmetric matrices and nonnegative functions}\label{sec:spectral}

The real-symmetric specialization has an additional sharpness property.
The lower bounds below use nonnegative functions, whereas the potentials
in the proof of Theorem~\ref{thm:complex} give functions of integral zero.

\begin{corollary}
\label{cor:levy-spectrum}
Let $A=A^T\in\mathbb R^{n\times n}$ have smallest and largest
eigenvalues $a\le b$, and let $T_A$ have symbol
\[
 m_A(\xi)=\frac{\langle A\xi,\xi\rangle}{|\xi|^2}
 \quad(\xi\ne0),\qquad m_A(0)=0.
\]
Then, for real- or complex-valued functions,
\begin{equation}\label{eq:levy-spectrum}
  \|T_A\|_{L^1(\mathbb R^n)\to L^{1,\infty}(\mathbb R^n)}
 =\max\{|a|,|b|,b-a\}.
\end{equation}
The coefficient remains optimal even when $f\in C_c^\infty(\mathbb R^n)$
and $f\ge0$. In particular,
if $\widehat{R_j f}(\xi)=i\xi_j|\xi|^{-1}\widehat f(\xi)$, then
\begin{equation}\label{eq:levy-riesz-examples}
 \|R_j^2\|_{L^1\to L^{1,\infty}}=1,
 \qquad
 \|R_jR_k\|_{L^1\to L^{1,\infty}}=1\quad(j\ne k),
\end{equation}
and $\|R_1^2-R_2^2\|_{L^1\to L^{1,\infty}}=2$ for $n\ge2$.
\end{corollary}

\begin{proof}
Since $W_A=[a,b]$, Theorem~\ref{thm:complex} gives
\[
 \|T_A\|_{L^1\to L^{1,\infty}}
 \le 2\operatorname{rad}\{0,a,b\}
 =\max\{|a|,|b|,b-a\}.
\]
If $a=b$, sharpness follows from $T_A=aI$. Otherwise, an orthogonal change
of variables allows us to assume that $A$ is diagonal,
with first two entries $b,a$.

Let $C$ be a weak-type coefficient valid for every nonnegative
$f\in C_c^\infty(\mathbb R^n)$. By approximation in $L^1\cap L^2$,
the same coefficient applies to bounded, compactly supported $f\ge0$. Put
\[
 Q_{R,S}=[-R,R]\times[-S,S]\times[-R,R]^{n-2},
 \qquad \chi_{R,S}=\mathbf1_{Q_{R,S}}.
\]
For each $k\in\mathbb Z$, Plancherel and dominated convergence
give
\[
 \lim_{S\to\infty}\lim_{R\to\infty}
 \frac{\|T_A(\chi_{R,S}e^{ikx_1})
             -s_k\chi_{R,S}e^{ikx_1}\|_2^2}{|Q_{R,S}|}=0,
 \qquad
 s_k=\begin{cases}b,&k\ne0,\\a,&k=0.\end{cases}
\]
Indeed, after rescaling the frequency variables, the symbol
at $k=0$ tends to $a$ as $R\to\infty$. For $k\ne0$, it first
tends to
\[
 \frac{bk^2+a(\eta_2/S)^2}{k^2+(\eta_2/S)^2},
\]
and then to $b$ as $S\to\infty$.

Let $F$ be a nonnegative trigonometric polynomial on the
normalized circle, and write $\overline F=\int_{\mathbb T}F$.
Summing its finitely many Fourier modes, applying the weak
estimate to $\chi_{R,S}F(x_1)$, and using periodic averaging
and Chebyshev's inequality yields
\begin{equation}\label{eq:levy-gaussian-circle}
 \lambda\,m_{\mathbb T}
 \{|bF+(a-b)\overline F|>\lambda\}
 \le C\overline F.
\end{equation}
For $0<\varepsilon<\lambda$, apply the weak estimate at
$\lambda-\varepsilon$ and Chebyshev's inequality to the error at level
$\varepsilon$. Let $R\to\infty$, then $S\to\infty$, and finally
$\varepsilon\downarrow0$.

Taking $F=1$ gives $C\ge|a|$. Nonnegative Fej\'er
approximation extends \eqref{eq:levy-gaussian-circle} to
$F=\mathbf1_I$, where $m_{\mathbb T}(I)=\tau\in(0,1)$.
The function $bF+(a-b)\overline F$ equals $b+(a-b)\tau$ on $I$ and $(a-b)\tau$
on its complement. Hence
\[
 C\ge |b+(a-b)\tau|,
 \qquad C\ge(b-a)(1-\tau).
\]
Letting $\tau\downarrow0$ gives $C\ge|b|$ and $C\ge b-a$,
proving the asserted sharpness.

For $n\ge2$, the coefficient matrices for $-R_j^2$,
$-R_jR_k$ ($j\ne k$), and $R_1^2-R_2^2$ have extreme
eigenvalues $0,1$; $-1/2,1/2$; and $-1,1$, respectively.
For $n=1$, $-R_1^2=I$. The stated examples follow.
\end{proof}

The exact scalar norm in Corollary~\ref{cor:levy-spectrum} does not
determine the norm of the full matrix-valued transform
$\nabla^2(-\Delta)^{-1}$. Its Hilbert--Schmidt upper bound is given by
Theorem~\ref{thm:hessian-upper}, and its sharpness in dimensions two
and three is proved in Appendix~\ref{app:hessian-sharpness}.

\subsection{Examples}

\paragraph{The Beurling--Ahlfors transform.}
In dimension two, take
\begin{align}
 A_{\mathrm{BA}}&=
 \begin{pmatrix}1&-i\\-i&-1\end{pmatrix},
 &m_{A_{\mathrm{BA}}}(\xi)
 &=\frac{(\xi_1-i\xi_2)^2}{|\xi|^2},
 \label{new:cx:beurling-matrix}\\
 W_{A_{\mathrm{BA}}}&=\{e^{-2it}:0\le t<2\pi\},
 &r_{A_{\mathrm{BA}}}&=1.
 \label{new:cx:beurling-range}
\end{align}
Thus the Beurling--Ahlfors transform
$\mathcal S=T_{A_{\mathrm{BA}}}$ satisfies
\begin{equation}\label{new:cx:beurling-exact}
 \|\mathcal S\|_{L^1(\mathbb R^2;\mathbb C)\to
                      L^{1,\infty}(\mathbb R^2;\mathbb C)}=2.
\end{equation}
The same coefficient is sharp even for nonnegative real $f\in C_c^\infty$. Indeed, for real $f$,
\[
 |\mathcal Sf|\ge|\operatorname{Re}\mathcal Sf|
 =|(-R_1^2+R_2^2)f|,
\]
and Corollary~\ref{cor:levy-spectrum} gives the lower bound $2$
on precisely that class. Ba\~nuelos and Janakiraman \cite{BJweak}
obtained the sharp coefficient $1/\log 2$ for real-valued radial
functions and conjectured the same coefficient for arbitrary
real-valued $f$. Guerra \cite[Corollary~1.2]{Guerra} proves
the sharp coefficient $2$ for $\mathcal S$ on real-valued functions by a
quasiconvexity argument. Equation~\eqref{new:cx:beurling-exact}
gives the same exact value for complex-valued functions.

\paragraph{Diagonal matrices.}
For a complex diagonal matrix,
\begin{align}
 A&=\operatorname{diag}(a_1,\ldots,a_n),
 &W_A&=\operatorname{conv}\{a_1,\ldots,a_n\},\notag\\
 \|T_A\|_{L^1\to L^{1,\infty}}
 &=2\operatorname{rad}\{0,a_1,\ldots,a_n\}.
 \label{new:cx:diagonal-matrix}
\end{align}
Indeed, $\theta^TA\theta=\sum_j\theta_j^2a_j$ and every nonnegative
vector $(\theta_j^2)$ with sum one occurs.

For example, if $\omega=e^{2\pi i/3}$ and
$A=\operatorname{diag}(1,\omega,\omega^2)$, then
\begin{align}
 W_A&=\operatorname{conv}\{1,\omega,\omega^2\},
 &r_A&=1,
 &\|T_A\|_{L^1\to L^{1,\infty}}&=2.
 \label{new:cx:equilateral-norm}
\end{align}
The directions realizing the selected values of $W_A$ are real, although
both the coefficients and the test functions may be complex.
No commutation of $\operatorname{Re}A$ and $\operatorname{Im}A$ is required.

\subsection{Elliptic changes of variables}\label{new:app:elliptic}
\begin{corollary}\label{new:app:elliptic-cor}
Let $S=S^T>0$ be real, $A=A^T\in\mathbb C^{n\times n}$,
$L_S=-\sum S_{jk}\partial_j\partial_k$, and $B=S^{-1/2}AS^{-1/2}$.
For every nonempty open $\Omega\subset\mathbb R^n$,
\[
 \sup_{u\in C_c^\infty(\Omega;\mathbb C),\ L_Su\ne0}
 \frac{\|D_Au\|_{1,\infty}}{\|L_Su\|_1}
 =2\operatorname{rad}(\{0\}\cup W_B).
\]
The multiplier $\xi^TA\xi/(\xi^TS\xi)$ has the same exact norm.
\end{corollary}
\begin{proof}
Set $v(y)=u(S^{1/2}y)$. Then $L_Su(S^{1/2}y)=-\Delta v(y)$
and $D_Au(S^{1/2}y)=D_Bv(y)$; both norms acquire the same
factor $(\det S)^{1/2}$. Apply Theorem~\ref{thm:complex}.
For the lower bound on $\Omega$, translate and dilate the
compactly supported potentials into a cube in $S^{-1/2}\Omega$;
the ratio is unchanged.
\end{proof}
For an explicit two-dimensional example, let
$A_\varphi=\operatorname{diag}(1,e^{i\varphi})$, $0\le\varphi\le\pi$.
Then
\begin{align}
 W_{A_\varphi}&=[1,e^{i\varphi}],\notag\\
 2\operatorname{rad}\{0,1,e^{i\varphi}\}
 &=\begin{cases}
    (\cos(\varphi/2))^{-1},&0\le\varphi\le\pi/2,\\
    2\sin(\varphi/2),&\pi/2\le\varphi\le\pi.
   \end{cases}
 \label{new:app:phase-constant}
\end{align}
For $0<\varphi<\pi/2$, the three points form an acute triangle;
its circumradius is
$|1-e^{i\varphi}|/(2\sin\varphi)=1/(2\cos(\varphi/2))$.
For $\pi/2\le\varphi\le\pi$, the smallest disk has the segment
$[1,e^{i\varphi}]$ as a diameter. The case $\varphi=0$ is immediate.
Consequently,
\begin{equation}\label{new:app:phase-estimate}
 \|\partial_1^2u+e^{i\varphi}\partial_2^2u\|_{1,\infty}
 \le2\operatorname{rad}\{0,1,e^{i\varphi}\}\,\|\Delta u\|_1,
 \qquad u\in C_c^\infty(\mathbb R^2;\mathbb C),
\end{equation}
with the exact coefficient in \eqref{new:app:phase-constant}.
In particular, the exact coefficients at $\varphi=\pi/3,\pi/2,
2\pi/3$ are $2/\sqrt3,\sqrt2,\sqrt3$, respectively.

\subsection{The full Hessian}
\label{new:sec:euclidean}

The centered local estimate applies both to scalar functions
whose transforms are matrix-valued and to vector-valued functions. The first case
gives the full-Hessian upper bound; the second gives the exact
weak-type norms of the Helmholtz--Leray projections.

\begin{proof}[Proof of Theorem~\ref{thm:hessian-upper}]
Let $n\ge2$, set $r=\sqrt{1-1/n}$, and take
\[
 C:\mathbb C\longrightarrow\mathbb C^{n\times n},
 \qquad Cz=-\frac{z}{n}I_n.
\]
For $\theta\in S^{n-1}$,
\begin{align}
 \|C\|^2&=\frac1n\le1-\frac1n=r^2,
 \label{new:hs:center}\\
 \left|-\theta\theta^T+\frac1nI_n\right|_{\mathrm{HS}}^2
 &=1-\frac1n=r^2.
 \label{new:hs:radius}
\end{align}
Theorem~\ref{thm:local-centered}, with $D=\nabla^2$, therefore gives
\begin{equation}\label{new:hs:upper}
 \|H_nf\|_{L^{1,\infty}(\mathrm{HS})}
 \le2\sqrt{1-\frac1n}\,\|f\|_1.
\end{equation}
\end{proof}

For $u\in C_c^\infty(\mathbb R^n;\mathbb C)$,
$H_n(-\Delta u)=\nabla^2u$, so
\begin{equation}\label{new:app:poisson-estimate}
 \|\nabla^2u\|_{L^{1,\infty}(\mathrm{HS})}
 \le2\sqrt{1-\frac1n}\,\|\Delta u\|_1.
\end{equation}
The lower bounds and exact values in dimensions two and three are proved
in Appendix~\ref{app:hessian-sharpness}.

\subsection{Helmholtz--Leray projections}

\begin{theorem}\label{new:app:helmholtz}
Let $n\ge2$, and define
\begin{equation}\label{new:app:helmholtz-symbols}
 \widehat{\mathbb QF}(\xi)
 =\frac{\xi\xi^T}{|\xi|^2}\widehat F(\xi),
 \qquad \mathbb P=I-\mathbb Q.
\end{equation}
Use the Euclidean norm on real vectors and its Hermitian extension
on complex vectors. Then, over either real or complex fields,
\begin{equation}\label{new:app:helmholtz-exact}
 \|\mathbb Q\|_{L^1(\mathbb R^n;\mathbb F^n)
                      \to L^{1,\infty}(\mathbb R^n;\mathbb F^n)}
 =\|\mathbb P\|_{L^1(\mathbb R^n;\mathbb F^n)
                      \to L^{1,\infty}(\mathbb R^n;\mathbb F^n)}
 =1,
 \qquad \mathbb F\in\{\mathbb R,\mathbb C\}.
\end{equation}
\end{theorem}

\begin{proof}
Take $B=-\Delta$ and $D=-\nabla\operatorname{div}$ for $\mathbb Q$,
or $D=-\Delta+\nabla\operatorname{div}$ for $\mathbb P$.
In either case the symbol $m(\xi)$ of $DB^{-1}$ is an orthogonal
projection, so $\|m(\xi)-I/2\|=1/2$ for $\xi\ne0$, and
Theorem~\ref{thm:local-centered} with $C=I/2$, $r=1/2$ gives
\begin{equation}\label{new:app:helmholtz-upper}
 \|\mathbb QF\|_{1,\infty}\le\|F\|_1,\qquad
 \|\mathbb PF\|_{1,\infty}\le\|F\|_1.
\end{equation}

For sharpness, let $Q_k=(0,1)^k$ and extend
$\varphi_k(x)=\operatorname{dist}(x,\partial Q_k)$ by zero off $Q_k$.
The field $F=\nabla\varphi_n$ satisfies
$\mathbb QF=F$ and $|F|=\mathbf1_{Q_n}$ almost everywhere.
For $\mathbb P$, write $x=(x',x'')\in\mathbb R^2\times\mathbb R^{n-2}$
and take
\[
 F(x)=\mathbf1_{Q_{n-2}}(x'')
       (\partial_2\varphi_2(x'),-\partial_1\varphi_2(x'),0,\ldots,0),
\]
omitting the indicator when $n=2$. Then $\operatorname{div}F=0$
in distributions, so $\mathbb PF=F$, and again $|F|=\mathbf1_{Q_n}$.
Both real fields satisfy $\|F\|_{1,\infty}=|Q_n|=\|F\|_1$.
\end{proof}

\begin{corollary}\label{new:app:stokes}
Let $n\ge2$, $\nu>0$, and $F\in C_c^\infty(\mathbb R^n;\mathbb F^n)$.
For the whole-space system $-\nu\Delta u+\nabla p=F$,
$\operatorname{div}u=0$, normalized by
$\nabla p=\mathbb QF$ and $-\nu\Delta u=\mathbb PF$, one has
\[
 \|\nabla p\|_{1,\infty}\le\|F\|_1,\qquad
 \nu\|\Delta u\|_{1,\infty}\le\|F\|_1.
\]
Both constants are optimal, also for smooth compactly supported
forces, and both maps extend to $L^1$.
\end{corollary}
\begin{proof}
The estimates and extensions follow from Theorem~\ref{new:app:helmholtz}.
For each extremizing field $F$ above and its projection $T$, take
$F_\varepsilon=\rho_\varepsilon*F$ with a smooth compactly supported
mollifier. Then $TF_\varepsilon=F_\varepsilon$, and $F_\varepsilon\to F$
in $L^1$ and almost everywhere. Fatou's lemma for strict level sets
gives $1=\|F\|_{1,\infty}\le\liminf_{\varepsilon\downarrow0}
\|TF_\varepsilon\|_{1,\infty}$, while $\|F_\varepsilon\|_1\to1$.
\end{proof}

\section{Nonlocal operators}\label{sec:nonlocal}
On $\{u=0\}$ the potential $v$ vanishes. Positivity bounds
$(A-B)v$ there for generator ratios and the modulated jump term
for L\'evy multipliers. Centering gives coefficient $1$ for
positive generator ratios, while signed or complex jump modulations
lead to the sharp L\'evy coefficient and its disk refinement.
\subsection{Ratios of commuting generators}\label{new:sec:markov}

Under the hypotheses of Theorem~\ref{thm:markov}, let $L=A+B$.
Since $a^2+b^2\le(a+b)^2\le2(a^2+b^2)$ for $a,b\ge0$,
joint spectral calculus gives
\begin{equation}\label{new:mk:domain}
 D(L)=D(A)\cap D(B),\qquad e^{-tL}=e^{-tA}e^{-tB}.
\end{equation}
Thus $e^{-tL}$ is sub-Markovian. For any symmetric sub-Markov
semigroup $P_t$, self-adjointness and positivity give
$\|P_tz\|_1\le\|z\|_1$ by duality, first on $L^1\cap L^2$ and
then by density. If $0\le z\in L^\infty$ is supported on a set
$S$ of finite measure, then
$\int_{S^c}P_tz\le\int_S(z-P_tz)$, so
\begin{equation}\label{new:mk:l1-continuity}
 \|P_tz-z\|_1\le2\mu(S)^{1/2}\|P_tz-z\|_2\longrightarrow0.
\end{equation}
Density gives strong continuity on $L^1$.

\begin{lemma}\label{new:mk:zero-set}
If $u,v\in D(L)$ and $|v|\le u$, then, almost everywhere on
$F=\{u=0\}$,
\begin{equation}\label{new:mk:zero-bounds}
 |Av|\le-Au,\qquad |Bv|\le-Bu,\qquad |(A-B)v|\le-Lu.
\end{equation}
\end{lemma}
\begin{proof}
On $F$, $u=v=0$. For $H=A,B$, positivity gives
\[
 \left|\frac{v-e^{-tH}v}{t}\right|
 \le\frac{e^{-tH}u}{t}=-\frac{u-e^{-tH}u}{t}.
\]
By \eqref{new:mk:domain} the difference quotients converge in $L^2$.
An almost-everywhere convergent subsequence gives $|Hv|\le-Hu$ on $F$.
Adding the two estimates gives the last inequality.
\end{proof}

\begin{proof}[Proof of Theorem~\ref{thm:markov}]
In Theorem~\ref{thm:centered} take the base generator $L$, $D=A$,
$C=I/2$ and $r=1/2$. Joint spectral calculus gives
\[
 \|Av\|_2\le\|Lv\|_2,\qquad
 \left\|A(L+\delta)^{-1}-\tfrac12I\right\|_{2\to2}
 \le\sup_{a,b\ge0}\left|\frac{a}{a+b+\delta}-\frac12\right|
 =\frac12.
\]
On $\{u=0\}$, Lemma~\ref{new:mk:zero-set} gives
$|(A-L/2)v|=|(A-B)v|/2\le(-Lu)/2$. The theorem gives
\eqref{eq:markov-weak}, with the quotient zero on $\ker L$.

On the uniform two-point space take $P$ to be averaging, $A=I-P$,
and $B=0$. Then $e^{-tA}=e^{-t}I+(1-e^{-t})P$ is Markov and
$A(A+B)^{-1}=I-P$. For $f=(1,0)$,
\[
 (I-P)f=(1/2,-1/2),\qquad
 \|(I-P)f\|_{1,\infty}=1/2=\|f\|_1.
\]
\end{proof}

\subsection{Independent sums and Schr\"odinger factors}
\label{new:sec:independent}
\begin{corollary}\label{new:app:products}\label{new:app:schrodinger}
Let $L_j$ be nonnegative self-adjoint sub-Markov generators on
independent $\sigma$-finite factors. Set $L=\sum_{j=1}^mL_j$,
$A_a=\sum_{j=1}^ma_jL_j$, where $0\le a_j\le1$, and
$a_* =\max_j a_j$. With the quotient zero on $\ker L$,
\begin{equation}\label{new:app:products-weak}
 \|A_aL^{-1}f\|_{1,\infty}\le a_*\|f\|_1.
\end{equation}
In particular, $\|A_au\|_{1,\infty}\le a_*\|Lu\|_1$ for
$u\in\bigcap_jD(L_j)$ with $Lu\in L^1$.
This applies to $L_j=-\Delta_{x_j}+V_j(x_j)$ with
$0\le V_j\in L^1_{\rm loc}$, realized by their closed forms.
For each fixed coefficient vector, $a_*$ is optimal uniformly
over these potentials.
\end{corollary}
\begin{proof}
If $a_*>0$, split $L=A_0+B_0$ with
$A_0=\sum_j(a_j/a_*)L_j$ and
$B_0=\sum_j(1-a_j/a_*)L_j$.
Their semigroups are products of sub-Markov semigroups and they
strongly commute. Theorem~\ref{thm:markov} gives the bound;
joint spectral calculus gives $A_aL^{-1}Lu=A_au$.
For the Schr\"odinger factors, the form
$\int(|\nabla v|^2+V_j|v|^2)$ is closed on
$H^1\cap L^2(V_j\,dx_j)$ and decreases under normal truncation,
so its semigroup is sub-Markovian \cite{AuscherBenAli}.
Taking every $V_j=0$ gives the real coefficient matrix
$\operatorname{diag}(a_1I_{d_1},\ldots,a_mI_{d_m})$, whose exact
norm is $a_*$ by Corollary~\ref{cor:levy-spectrum}.
The case $a_*=0$ is immediate.
\end{proof}
The same argument applies to independent graph generators.
Independence is essential to this verification: in the same
variables $-\Delta$ and multiplication by $V$ need not commute.
The strong $L^1$ estimates for $VH^{-1}$ and $\Delta H^{-1}$ in
\cite[Theorem~4.3]{AuscherBenAli} concern a different decomposition.
\subsection{L\'evy multipliers and disk constraints}\label{sec:levy}
Let $n\ge1$ and let $\nu$ be a positive Borel measure on $\mathbb R^n$
satisfying
\begin{equation}\label{eq:levy-integrability}
 \nu(\{0\})=0,\qquad
 \int_{\mathbb R^n}(1\wedge |z|^2)\,\nu(dz)<\infty.
\end{equation}
Let $\rho$ be a finite positive Borel measure on $S^{n-1}$, and let
$\phi,\psi$ be bounded complex-valued measurable functions on the
respective measure spaces. Set
\begin{align}
 a(\xi)&=\int_{\mathbb R^n}(1-\cos(\xi\cdot z))\phi(z)\,\nu(dz)
       +\frac12\int_{S^{n-1}}(\xi\cdot\theta)^2
                    \psi(\theta)\,\rho(d\theta),\label{eq:levy-a}\\
 b(\xi)&=\int_{\mathbb R^n}(1-\cos(\xi\cdot z))\,\nu(dz)
       +\frac12\int_{S^{n-1}}(\xi\cdot\theta)^2
                    \,\rho(d\theta),\label{eq:levy-b}\\
 m(\xi)&=\begin{cases}
             a(\xi)/b(\xi),&b(\xi)>0,\\
             0,&b(\xi)=0.
           \end{cases}\label{eq:levy-m}
\end{align}
The integrals converge absolutely. With
$M=\max\{\|\phi\|_{L^\infty(\nu)},\|\psi\|_{L^\infty(\rho)}\}$,
$|a|\le Mb$, so the multiplier $\widehat{T_m f}=m\widehat f$
has $L^2$ norm at most $M$.

\begin{lemma}
\label{lem:levy-disk}
Suppose that
$|\phi-c|\le r$ $\nu$-almost everywhere and
$|\psi-c|\le r$ $\rho$-almost everywhere, where
$c\in\mathbb C$ and $r\ge0$. Then
\begin{equation}\label{eq:levy-disk}
 \|T_m f\|_{1,\infty}
 \le\bigl(r+\max\{r,|c|\}\bigr)\|f\|_1.
\end{equation}
In particular, if the modulations belong to a real interval
$[a,b]$, the coefficient is at most
$\max\{|a|,|b|,b-a\}$.
\end{lemma}
\begin{proof}
First suppose $|c|\le r$, $\rho=0$, $\nu$ is finite and symmetric,
and $\phi$ is even. Put
\begin{equation}\label{eq:levy-jump-operators}
 \kappa=\nu(\mathbb R^n),\qquad
 Jv=\nu*v,\qquad B=\kappa I-J,\qquad
 Dv=\left(\int\phi\,d\nu\right)v-(\phi\nu)*v.
\end{equation}
Then $e^{-tB}=e^{-t\kappa}\sum_{k\ge0}t^kJ^k/k!$ is a positive
contraction semigroup on $L^1$ and $L^2$. Since $|a-cb|\le rb$,
Plancherel gives $\|Dv\|_2\le(|c|+r)\|Bv\|_2$ and
\[
 \left|\frac{a}{b+\delta}-c\right|
 \le\frac{rb+|c|\delta}{b+\delta}\le r\qquad(\delta>0).
\]
For $|v|\le u$, on $\{u=0\}$ one has
\begin{equation}\label{eq:levy-offsupport}
 |(D-cB)v|=|((\phi-c)\nu)*v|
 \le rJ|v|\le rJu=r(-Bu).
\end{equation}
Theorem~\ref{thm:centered} with $C=cI$ gives coefficient $2r$.

For a general jump measure, symmetrize $\nu$ and $\phi\nu$ by
averaging each with its reflection. The density of the second average
relative to the first is a convex combination of $\phi(z)$ and
$\phi(-z)$, so it lies in the same disk. The analogous symmetrization
of $\rho,\psi$ also preserves the symbols, whose weights are even.
After symmetrization, put
\[
 \nu_\varepsilon
 =\mathbf1_{\{|z|>\varepsilon\}}\nu
  +\varepsilon^{-2}(\theta\mapsto\varepsilon\theta)_\#\rho,
\]
with modulations $\phi(z)$ on $|z|>\varepsilon$ and $\psi(\theta)$
at $z=\varepsilon\theta$. This measure is finite, and
\[
 0\le\varepsilon^{-2}(1-\cos(\varepsilon\xi\cdot\theta))
 \le\tfrac12(\xi\cdot\theta)^2.
\]
Dominated convergence gives $a_\varepsilon\to a$, $b_\varepsilon\to b$.
Where $b=0$, both terms of \eqref{eq:levy-b} vanish, hence
$b_\varepsilon=a_\varepsilon=0$. Thus $m_\varepsilon\to m$ everywhere,
with $|m_\varepsilon|\le|c|+r$. Plancherel gives strong $L^2$
convergence. Fatou's lemma along an almost-everywhere convergent
subsequence and Lemma~\ref{lem:weak-extension} give the bound on $L^1$.

If $|c|>r$, put $R=(|c|+r)/2$ and $d=Rc/|c|$. Then $|d|=R$
and $|z-c|\le r$ implies $|z-d|\le r+|c-d|=R$. The preceding
case gives $2R=|c|+r$. For a real interval $[a,b]$, take
$c=(a+b)/2$ and $r=(b-a)/2$ in \eqref{eq:levy-disk}.
\end{proof}

\begin{proof}[Proof of Theorem~\ref{thm:levy}]
Take $c=0$ and $r=1$ in Lemma~\ref{lem:levy-disk}.
For sharpness, Theorem~\ref{thm:disk-sharpness} uses one fixed
four-point measure with modulation values $c+r=1$ and $c-r=-1$
and nonnegative $f\in C_c^\infty(\mathbb R^n)$.
\end{proof}

\paragraph{Stable ratios.}
For $0<s<2$, a finite positive measure $\sigma$ on the sphere and
$|\varphi|\le1$ give the ratios
\[
 \frac{\int_{S^{n-1}}|\xi\cdot\theta|^s
                  \varphi(\theta)\,\sigma(d\theta)}
      {\int_{S^{n-1}}|\xi\cdot\theta|^s\,\sigma(d\theta)},
\]
with value zero when the denominator vanishes. Indeed, choose the
polar L\'evy measure $r^{-1-s}\,dr\,\sigma(d\theta)$ and use
$\int_0^\infty(1-\cos rt)r^{-1-s}\,dr=C_s|t|^s$,
where $0<C_s<\infty$ follows from the bounds at zero and infinity
and the identity follows by scaling.

By Theorem~\ref{thm:levy}, the weak-type $(1,1)$ norm of each such multiplier is at most $2$.

For real modulations $0\le\phi,\psi\le1$, the numerator $a$
and the difference $b-a$ are nonnegative L\'evy exponents.
Their self-adjoint convolution generators strongly commute and
have sub-Markovian semigroups. Thus the coefficient $1$ in this
interval case follows also from Theorem~\ref{thm:markov}.
The disk lemma additionally treats complex modulations.

\subsection{Compact Lie groups}\label{sec:compact-levy}
The same argument applies to the time-independent multipliers of
Applebaum and Ba\~nuelos \cite[Sections~4.2, 4.4 and 4.5]{ApplebaumBanuelos}.
Let $G$ be a compact Lie group with normalized Haar measure, and
let $Y_1,\ldots,Y_q$ be left-invariant real vector fields such that
$B_0=-\sum_jY_j^2$ is bi-invariant. Let $\nu$ be a conjugation-invariant
L\'evy measure: $\nu(\{e\})=0$, it is finite off every neighborhood
of $e$, and has finite second moment in local coordinates near $e$.
Set
\begin{align}
 K_\tau v(x)&=v(x)-\tfrac12\bigl(v(x\tau)+v(x\tau^{-1})\bigr),\notag\\
 B&=B_0+\int_GK_\tau\,\nu(d\tau),
 &D_{A,\psi}&=-\sum_{j,k}A_{jk}Y_jY_k+
                    \int_G\psi(\tau)K_\tau\,\nu(d\tau).
 \label{eq:compact-generator}
\end{align}
Here $A\in\mathbb C^{q\times q}$ and $\psi$ is bounded measurable;
$A$ need not be symmetric and $\psi$ need not be central.
The integrals are initially defined on smooth functions.
We use the nonnegative self-adjoint realization of $B$, whose
semigroup is symmetric Markov. Inversion symmetry of $\nu$ is
unnecessary because $K_\tau$ symmetrizes the measure.
Either the diffusion or the jump part may be absent.

\begin{corollary}\label{thm:compact-levy}
The factorization $T_{A,\psi}=D_{A,\psi}B^{-1}$, zero on the
entire kernel of $B$, extends uniquely to $L^1(G;\mathbb C)$, with
\begin{equation}\label{eq:compact-weak}
 \|T_{A,\psi}f\|_{1,\infty}
 \le2\max\{\|A\|,\|\psi\|_{L^\infty(\nu)}\}\|f\|_1.
\end{equation}
If $\|A-cI_q\|\le r$ and $|\psi-c|\le r$ almost everywhere,
where $c\in\mathbb C$ and $r\ge0$, then
\begin{equation}\label{eq:compact-disk-bound}
 \|T_{A,\psi}f\|_{1,\infty}
 \le\bigl(r+\max\{r,|c|\}\bigr)\|f\|_1.
\end{equation}
The matrix norm is the operator norm. Conditions on an absent part
are omitted and its contribution to the maximum is zero.
The constants are independent of the group, dimension, and generator.
For real $A$ and $\psi$, the multiplier preserves real-valued functions.
\end{corollary}

\begin{proof}
Use $\widehat f(\pi)=\int_G f(x)\pi(x)^*\,dx$ and
$Yf(x)=\left.\frac{d}{dt}f(x\exp(tY))\right|_{t=0}$.
For an irreducible unitary representation $\pi$, put $Z_j=d\pi(Y_j)$.
Right translation by $\tau$ has Fourier transform
$\widehat{f(\,\cdot\,\tau)}(\pi)=\pi(\tau)\widehat f(\pi)$, so
the Fourier matrix of $K_\tau$ is
$K_\tau(\pi)=I-(\pi(\tau)+\pi(\tau)^*)/2\ge0$.
Centrality and Schur's lemma give
\[
 -\sum_jZ_j^2=\beta_\pi I,\qquad
 \int_GK_\tau(\pi)\,d\nu=j_\pi I,\qquad
 b_\pi=\beta_\pi+j_\pi\ge0.
\]
Let $N(\pi)=-\sum_{j,k}A_{jk}Z_jZ_k+
\int_G\psi K_\tau(\pi)\,d\nu$ and
$\Lambda=\max\{\|A\|,\|\psi\|_\infty\}$.
Writing $Zw=(Z_jw)_{j=1}^q$, the diffusion matrix is
$Z^*(A\otimes I)Z$ with $Z^*Z=\beta_\pi I$. For the jump part,
Cauchy--Schwarz applied to $K_\tau(\pi)^{1/2}w$ and
$K_\tau(\pi)^{1/2}z$ gives
$\|\int_G\psi K_\tau(\pi)\,d\nu\|\le\|\psi\|_\infty j_\pi$.
The first bound below holds for every $A,\psi$ as above. For the
second, apply the same estimates to $A-cI_q$ and $\psi-c$.
\[
 \|N(\pi)\|\le\Lambda b_\pi,\qquad
 \|N(\pi)-cb_\pi I\|\le rb_\pi
 \quad\hbox{under the disk assumptions}.
\]
Plancherel gives $\|D_{A,\psi}v\|_2\le\Lambda\|Bv\|_2$ and
defines the multiplier $N(\pi)/b_\pi$, set to zero when $b_\pi=0$.

First assume $\nu$ finite and $|c|\le r$. Let $L=-\sum_kX_k^2$
be a bi-invariant elliptic Laplacian and put $B_\varepsilon=B+\varepsilon L$,
$D=D_{A,\psi}$. Then $D(B_\varepsilon)=W^{2,2}(G)$, and
$e^{-tB_\varepsilon}$ is a symmetric Markov semigroup, strongly
continuous on $L^1$ by \eqref{new:mk:l1-continuity}. With
$\widehat L(\pi)=\kappa_\pi I$ and $s=\varepsilon\kappa_\pi+\delta>0$,
\[
 \left\|\frac{N(\pi)}{b_\pi+s}-cI\right\|
 \le\frac{rb_\pi+|c|s}{b_\pi+s}\le r.
\]
For $|v|\le u$ and $F=\{u=0\}$, all differential terms in
$(D-cB_\varepsilon)v$ and $B_\varepsilon u$ vanish on $F$ by
Lemma~\ref{lem:second-locality} in coordinate charts. Hence on $F$,
\[
 |(D-cB_\varepsilon)v|
 \le\frac r2\int_G\bigl(u(\cdot\tau)+u(\cdot\tau^{-1})\bigr)\,d\nu
 =r(-B_\varepsilon u).
\]
Theorem~\ref{thm:centered} gives coefficient $2r$; taking
$c=0$, $r=\Lambda$ includes \eqref{eq:compact-weak}.

For general $\nu$, truncate outside decreasing conjugation- and
inversion-invariant neighborhoods of $e$ and let $\varepsilon\downarrow0$.
The multiplier matrices converge on each representation because
$K_\tau(\pi)=O(|\log\tau|^2)$ near $e$. If $b_\pi=0$, positivity
forces every truncated numerator to vanish; zero denominators are
assigned multiplier zero. The uniform bound $\Lambda$ gives strong
$L^2$ convergence by Plancherel. Fatou's lemma and
Lemma~\ref{lem:weak-extension} preserve the endpoint estimates.
For $|c|>r$, the containing-disk argument of
Lemma~\ref{lem:levy-disk}, also valid in operator norm, gives
coefficient $|c|+r$.
\end{proof}

Taking $B=L$ and $\nu=0$ gives
\[
 \|(-\sum A_{jk}X_jX_k)L^{-1}f\|_{1,\infty}\le2\|A\|\|f\|_1.
\]
For real symmetric $A$ with spectrum in $[a,b]$, the disk bound
improves the coefficient to $\max\{|a|,|b|,b-a\}$; it also applies
with jump modulation $\psi\in[a,b]$. In particular, $[0,1]$ gives
coefficient $1$. Individual sharpness on a fixed group is not asserted.

Subordinated Brownian motion gives further examples: if
$h(s)=\gamma s+\int_0^\infty(1-e^{-st})\,\rho(dt)$,
$\gamma\ge0$ and $\int(1\wedge t)\,\rho(dt)<\infty$, then
$B=h(L)$ has diffusion part $\gamma L$ and central jump measure
$\nu_h=\int_0^\infty p_t\,\rho(dt)$ off $e$, where $p_t$ is the
heat probability measure. This includes $h(s)=s^\alpha$, $0<\alpha<1$.

For a nonsymmetric central process with Fourier exponent
$\alpha_\pi$, use its symmetric generator, with
$b_\pi=-\operatorname{Re}\alpha_\pi$, and normalize the diffusion
fields accordingly, as in \cite[Section~4.5]{ApplebaumBanuelos}.
The result concerns the displayed time-independent multipliers.
The more general martingale-projection operators in that paper
have strong $L^p$ bounds obtained by duality and Burkholder's
inequality; those arguments do not supply the weak-type estimate,
since conditional expectation is not bounded on $L^{1,\infty}$.
Their general weak-type problem remains open here.

\section{Further applications}\label{sec:local}
Scalar functions may be real or complex and vector norms are Hilbert norms.
Inverse factorizations vanish on the kernel. Locality refers to the
numerator $D$ acting on a potential, as for the Schr\"odinger energy
gradient below. The independent-factor ratios in
Subsection~\ref{new:sec:independent} use commutation and positivity.

\subsection{The local principle}\label{sec:local-principle}
Let $L\ge0$ be self-adjoint with sub-Markovian semigroup and let
$D$ be a closed, possibly bundle-valued, gradient satisfying
\begin{equation}\label{eq:local-energy}
 D(L^{1/2})\subset D(D),\qquad
 \|Du\|_2\le c\|L^{1/2}u\|_2,\qquad
 \mathbf1_{\{u=0\}}Du=0,
\end{equation}
including for complex-valued $u$.
\begin{corollary}\label{cor:local}
Under \eqref{eq:local-energy},
$\|DL^{-1/2}f\|_{1,\infty}\le2c\|f\|_1$.
\end{corollary}
\begin{proof}
Take $B=L^{1/2}$. Bochner subordination and
\eqref{new:mk:l1-continuity} give the required semigroup properties.
Since $|v|\le u$ implies $\{u=0\}\subseteq\{v=0\}$,
\eqref{eq:local-energy} gives $Dv=0$ on $\{u=0\}$.
Apply Theorem~\ref{thm:main}(ii) with $K=1$ and $\eta=0$.
\end{proof}
See also \cite[Theorem~1.1, Remark~1.2 and Section~4.1]{OuhabazEndpoint2026},
with $L+\varepsilon$ regularization if $\ker L\ne\{0\}$.
With $B=L$ the same proof gives $\|DL^{-1}f\|_{1,\infty}\le2c\|f\|_1$
if $D(L)\subset D(D)$ and the $L^2$ bound and locality condition in
\eqref{eq:local-energy} hold with $L$ in place of $L^{1/2}$.
For closed gradients with the usual chain rule, locality follows
by applying closedness to $\phi_r(u)=r\arctan(u/r)$:
$\phi_r(u)\to0$ and $D\phi_r(u)\to\mathbf1_{\{u=0\}}Du$ in $L^2$.
Apply this to real and imaginary parts separately; multiplication
by $\sqrt V$ is local directly.

\subsection{Local gradients and Gaussian Hessians}\label{cor:local-applications}
The coefficient $2$ applies to each of the following pairs $(L,D)$:
\begin{enumerate}
\item The Laplacian and full gradient on Euclidean space or a torus,
or the Friedrichs Laplacian and closed differential on a complete
Riemannian manifold.
\item A densely defined closed Dirichlet form with a local Hilbertian
differential satisfying $D(D)=D(L^{1/2})$ and
$\|Du\|_2=\|L^{1/2}u\|_2$. A nonnegative killing potential gives
$(D,\sqrt V\,\cdot)$ whenever the sum form has dense domain;
in particular, $L=-\Delta+V$, $0\le V\in L^1_{\rm loc}(\mathbb R^n)$,
has energy gradient $(\nabla,\sqrt V\,\cdot)$.
\item The Gaussian generator $N=-\Delta+x\cdot\nabla$ with
$D=\nabla$ on standard Gaussian probability space.
\item A stratified-group sub-Laplacian $L=-\sum_{j=1}^mX_j^2$
with horizontal gradient $(X_j)_j$, for an orthonormal basis of the
first stratum and Haar measure.
\item $L_v=-\Delta-2v\cdot\nabla$ with $D=\nabla$ on
$e^{2v\cdot x}\,dx$.
\end{enumerate}
Integration by parts on the form core and closure give the energy
identity; the Dirichlet property and chain rule give the remaining
hypotheses of Corollary~\ref{cor:local}. See
\cite{Folland1975} for sub-Laplacians and
\cite{AuscherBenAli,Ouhabaz} for Schr\"odinger forms.
For the Gaussian Hessian, the identity
\[
 \|\nabla^2u\|_{L^2(\gamma;\mathrm{HS})}^2+
 \|\nabla u\|_2^2=\|Nu\|_2^2
\]
extends from polynomials to $D(N)$ by Hermite truncation.
The Gaussian density is locally bounded above and below by positive
constants, so $u\in W^{2,2}_{\mathrm{loc}}$ and
Lemma~\ref{lem:second-locality}, applied locally, gives
$\mathbf1_{\{u=0\}}\nabla^2u=0$. Taking $B=N$, $D=\nabla^2$ and $c=1$
gives $\|\nabla^2N^{-1}f\|_{1,\infty}\le2\|f\|_1$.
All these constants are independent of dimension.

The real Euclidean, manifold, and Gaussian bounds are in
\cite{GaussianHessian,Chen,GM,OSS}; earlier geometric hypotheses
appear in \cite{CoulhonDuong}. Ouhabaz's criterion
\cite{OuhabazEndpoint2026} also yields the complex coefficient $2$
and the same bound for $(\nabla,\sqrt V\,\cdot)(-\Delta+V)^{-1/2}$. Related
Schr\"odinger estimates are in \cite{Dziubanski2026}.
The real stratified-group and constant-drift bounds are in
\cite{MaoWangZhang2026,MukherjeeDrift2026}; earlier drift estimates
are in \cite{LiSjogrenWu2016}. The complex coefficients in
\cite{GM,MaoWangZhang2026} are $8/\pi$ and $4$, respectively.
The exact real coordinate norms in \cite{BHV} concern individual
components rather than the full vector.

\subsection{Inverse Ornstein--Uhlenbeck Riesz transforms}\label{sec:inverse-ou}
Let $Q=Q^T>0$ and let $F$ be a real $n\times n$ matrix whose
eigenvalues have negative real parts. Put
\[
 Q_\infty=\int_0^\infty e^{tF}Qe^{tF^T}\,dt,\qquad
 d\mu(x)=e^{\langle Q_\infty^{-1}x,x\rangle/2}\,dx .
\]
On $L^2(\mu)$ consider the inverse Ornstein--Uhlenbeck operator
\[
 Lu=-\tfrac12\operatorname{tr}(Q\nabla^2u)+(Fx)\cdot\nabla u
\]
with $-L$ the generator of the inverse Mehler semigroup
\cite[Proposition~2.5]{InverseMaximal}. Let $d_1\le\cdots\le d_n$ be
the eigenvalues of $\tfrac12 Q_\infty^{-1/2}QQ_\infty^{-1/2}$. Write
$a=\sum_jd_j$, $\kappa=d_n/d_1$, and $A=Q_\infty^{-1/2}FQ_\infty^{1/2}$.

\begin{corollary}\label{cor:inverse-ou}
Put $D_1u=Q^{1/2}\nabla u$ and $D_2u=Q^{1/2}(\nabla^2u)Q^{1/2}$.
For every complex $f\in L^1(\mu)$,
\begin{align*}
 \|D_1L^{-1/2}f\|_{1,\infty}
   &\le 2\sqrt{2\kappa}\,\|f\|_1,\\
 \|D_2L^{-1}f\|_{1,\infty}
   &\le 4\kappa\sqrt{1+d_1/a}\,\|f\|_1 .
\end{align*}
The target norms are Euclidean and Hilbert--Schmidt, respectively.
If $AA^T=A^TA$, the respective coefficients can be taken to be
$2\sqrt2$ and $4\sqrt{1+d_n/a}\le4\sqrt2$.
\end{corollary}
\begin{proof}
For $j=1,2$, take $B=L^{j/2}$ and $D=D_j$ in
Theorem~\ref{thm:main}(ii), with $c=\|D_jL^{-j/2}\|_{2\to2}$ as
estimated in Appendix~\ref{app:inverse-ou}.
Since $D(B)\subset W^{j,2}_{\mathrm{loc}}$, Lemma~\ref{lem:second-locality}
and its first-order argument give $D_jv=0$ almost everywhere on
$\{v=0\}$, so $K=1$, $\eta=0$, and the coefficient is $2c$.
\end{proof}
For $Q=I$ and $F=-I$, the Hessian coefficient is $4\sqrt{1+1/n}$.
When $A=A^T$, the gradient estimate for real $f$ also follows
from the Dirichlet space result of \cite{Chen}.

\subsection{Laguerre and Jacobi operators}
Two further pairs, with their natural polynomial self-adjoint
realizations, are
\begin{gather*}
 L_\alpha=-\sum_j[x_j\partial_j^2+(\alpha_j+1-x_j)\partial_j],
 \qquad D_\alpha=(\sqrt{x_j}\partial_j)_j,\\
 L_{\alpha,\beta}=-\sum_j[(1-x_j^2)\partial_j^2+
 (\beta_j-\alpha_j-(\alpha_j+\beta_j+2)x_j)\partial_j],\\
 D_{\alpha,\beta}=(\sqrt{1-x_j^2}\partial_j)_j.
\end{gather*}
Here $\alpha_j>-1$ for Laguerre and $\alpha_j,\beta_j>-1$ for Jacobi.
The probability densities are proportional to
$\prod_jx_j^{\alpha_j}e^{-x_j}$ on $(0,\infty)^n$ and
$\prod_j(1-x_j)^{\alpha_j}(1+x_j)^{\beta_j}$ on $(-1,1)^n$.
Both pairs satisfy
$\|DL^{-1/2}f\|_{1,\infty}\le2\|f\|_1$, uniformly in dimension
and the displayed parameters.

Their polynomial semigroups are Markovian
\cite[Section~2]{Laguerre} and \cite[Section~2]{Jacobi}.
Integration by parts has vanishing boundary fluxes
$x^{\alpha+1}e^{-x}$ and $(1-x)^{\alpha+1}(1+x)^{\beta+1}$.
Spectral truncation in the orthogonal polynomial bases therefore
identifies the closure of $D$ with domain $D(L^{1/2})$ and proves
the energy identity. On compact subsets of the open domains, the
weights and diffusion coefficients are bounded above and below
by positive constants; hence these are local weak derivatives.
Corollary~\ref{cor:local} applies. The polynomial realization is
essential: closing $C_c^\infty$ may impose different boundary
conditions, and unweighted derivatives are not asserted here.

\subsection{Countable products}
\begin{proposition}\label{prop:products}
Let $(X_j,\mu_j)$ be standard probability spaces carrying symmetric
conservative Markov generators $L_j$ and closed local gradients
$D_j$ with $D(D_j)=D(L_j^{1/2})$ and
$\|D_ju\|_2=\|L_j^{1/2}u\|_2$.
Writing $L_j,D_j$ also for their coordinate lifts, for $a_j>0$
the product generator $L=\sum_ja_jL_j$ has gradient $D=(\sqrt{a_j}D_j)_j$, and
$\|DL^{-1/2}f\|_{1,\infty}\le2\|f\|_1$.
\end{proposition}
\begin{proof}
Conservativity makes $T_t=\bigotimes_je^{-ta_jL_j}$ consistent
on cylinder functions; contractivity and density give a symmetric
Markov $C_0$-semigroup. Its form is
\[
 \mathcal E(u,u)=\sum_ja_j\|D_ju\|_2^2,
 \qquad D(\mathcal E)=
 \{u\in\bigcap_jD(D_j):\textstyle\sum_ja_j\|D_ju\|_2^2<\infty\}.
\]
Coordinate limits prove closedness; finite tensors give density,
and joint spectral calculus identifies this form with that of $T_t$.
The direct-sum gradient thus has the required energy identity.
Fubini and coordinate locality give
$\mathbf1_{\{u=0\}}D_ju=0$ for every $j$, so countability and
Corollary~\ref{cor:local} complete the proof.
\end{proof}
The factors may be Gaussian lines, circles, gamma or Jacobi spaces,
or conservative finite-volume manifolds, with no uniform spectral gap.
A potential $V\ge0$ may be added when the sum form has dense domain,
with gradient $(D,\sqrt V\,\cdot)$. This holds if $V\in L^1$,
since bounded finite-energy cylinders are dense in $L^2$.
Take $a_j=1$ and add unit killing in every factor. The product
of the first $N$ semigroups sends $1$ to $e^{-Nt}$, so its limit
on constants is discontinuous at $t=0$.

\subsection{Finite reflections}\label{sec:dunkl}
Let $R_+$ be a positive subsystem of a finite reduced root system,
$G$ its reflection group, $\sigma_\alpha$ reflection in
$\alpha^\perp$, and $\kappa\ge0$ a $G$-invariant multiplicity.
On $dw_\kappa=\prod_{\alpha\in R_+}
|\langle\alpha,x\rangle|^{2\kappa(\alpha)}\,dx$, set
\[
 T_ju=\partial_ju+\sum_{\alpha\in R_+}\kappa(\alpha)\alpha_j
 \frac{u-u\circ\sigma_\alpha}{\langle\alpha,x\rangle},\qquad
 L_\kappa=-\sum_jT_j^2,\qquad \nabla_\kappa=(T_j)_j,
\]
and let $M_\kappa$ count the roots in $R_+$ with positive multiplicity.
The standard self-adjoint realization has Markov heat semigroup and
\begin{equation}\label{eq:dunkl-energy}
 \|L_\kappa^{1/2}u\|_2^2=\|\nabla_\kappa u\|_2^2
 =\|\nabla u\|_2^2+
 \sum_{\alpha\in R_+}\frac{\kappa(\alpha)|\alpha|^2}{2}
 \left\|\frac{u-u\circ\sigma_\alpha}{\langle\alpha,x\rangle}\right\|_2^2;
\end{equation}
see \cite{Hejna}.
\begin{corollary}\label{cor:dunkl}
One has $\|\nabla_\kappa L_\kappa^{-1/2}f\|_{1,\infty}
\le2\sqrt{M_\kappa+1}\|f\|_1$. For $G$-invariant $f$, the
coefficient is $2$; the ordinary-gradient transform
$\nabla L_\kappa^{-1/2}$ has coefficient $2$ for every $f\in L^1$.
\end{corollary}
\begin{proof}
The Dunkl transform makes Schwartz functions a form core.
Here $\nabla$ denotes the weighted $L^2$ closure of the ordinary
gradient on Schwartz functions. Thus \eqref{eq:dunkl-energy} identifies the derivative and
reflection-quotient limits on $D(L_\kappa^{1/2})$. Off the
reflecting hyperplanes the weight is locally bounded above and
below by positive constants, so the ordinary derivatives are local
Sobolev derivatives; the hyperplanes have measure zero.
For $u\ge|v|$ and $E=\{u>0\}$, $\nabla_\kappa v$ vanishes outside
\[
 F=E\cup\bigcup_{\kappa(\alpha)>0}\sigma_\alpha E,
 \qquad w_\kappa(F)\le(M_\kappa+1)w_\kappa(E).
\]
Theorem~\ref{thm:main}(ii) applies with $c=1$, $K=M_\kappa+1$,
$\eta=0$. For the ordinary gradient, \eqref{eq:dunkl-energy} and
locality give $c=K=1$. For invariant $f\in L^1\cap L^2$,
$w=(L_\kappa^{1/2}+\delta)^{-1}f$ is invariant by $G$-invariance
of the form, so $\nabla_\kappa w=\nabla w$. Passing to the
$L^2$ limit and then using density on the invariant subspace gives
the same bound for $\nabla_\kappa L_\kappa^{-1/2}$ for $G$-invariant $f$.
\end{proof}
The reflected-support argument and real coefficients $M_\kappa+2$
and $2$ are from \cite[Theorem~1.2 and Section~5]{Mukherjee}.
The displayed improvement follows by height optimization, also
using Ouhabaz's complex decomposition \cite{OuhabazEndpoint2026};
optimality is not claimed. Reflection terms explain the failure
of ordinary locality, and the bound grows with $M_\kappa$.

\subsection{The flow-tree Riesz transform}\label{sec:flow}
Let $(\mathcal T,\mu)$ be a connected locally finite tree oriented
towards an end, with predecessor $p$, successors $s(x)$, and
$0<\mu(x)=\sum_{y\in s(x)}\mu(y)<\infty$. As in
\cite[Section~2.1]{MSTV}, put
\begin{equation}\label{eq:flow-operators}
 \begin{gathered}
 \Sigma f=f\circ p,\qquad
 \Sigma^*f(x)=\frac1{\mu(x)}\sum_{y\in s(x)}\mu(y)f(y),\\
 \nabla=I-\Sigma,\qquad
 \mathcal L=I-\tfrac12(\Sigma+\Sigma^*)=\tfrac12\nabla^*\nabla.
 \end{gathered}
\end{equation}
\begin{corollary}\label{cor:flow-riesz}
For every separable complex Hilbert space $\mathcal H$,
\begin{equation}\label{eq:flow-riesz}
 \|\nabla\mathcal L^{-1/2}f\|_{L^{1,\infty}(\mathcal T;\mathcal H)}
 \le4\|f\|_{L^1(\mathcal T;\mathcal H)},
\end{equation}
with a constant independent of the tree, weights, and target.
\end{corollary}
\begin{proof}
The Markov contractions $\Sigma,\Sigma^*$ satisfy $\Sigma^*\Sigma=I$;
hence $e^{-t\mathcal L}$ and, by subordination,
$e^{-tB}$ are Markov for $B=\sqrt{\mathcal L}$.
For $D=\nabla$, the energy and flow identities give
$\|Dv\|_2^2=2\|Bv\|_2^2$ and $\mu(p^{-1}E)=\mu(E)$.
If $u\ge\|v\|_{\mathcal H}$ and $E=\{u>0\}$, then $Dv$
vanishes outside $E\cup p^{-1}E$.
Theorem~\ref{thm:main}(ii), with $c=\sqrt2$, $K=2$ and $\eta=0$,
gives the coefficient $4$.
\end{proof}
The scalar boundedness is due to \cite[Theorem~C]{CAMV}.
For $\widetilde{\mathcal L}=\nabla^*\nabla$ the coefficient is
$2\sqrt2$.


\appendix

\section{Sharpness of the full-Hessian bound}
\label{app:hessian-sharpness}

Let $H_n=\nabla^2(-\Delta)^{-1}$, with the Hilbert--Schmidt norm
on matrices, and write
$\|F\|_{1,\infty}=\sup_{\lambda>0}\lambda|\{x:|F(x)|_{\mathrm{HS}}>\lambda\}|$.

\begin{theorem}\label{new:thm:hessian-sharpness}
For $n=2,3$,
\begin{equation}\label{new:hs:exact-values}
 \|H_n\|_{L^1(\R^n;\R)\to L^{1,\infty}}
 =\|H_n\|_{L^1(\R^n;\mathbb C)\to L^{1,\infty}}
 =2\sqrt{1-\frac1n}.
\end{equation}
For every nonempty open set $\Omega\subset\R^n$ in either dimension,
\begin{equation}\label{new:hs:open-set-sharpness}
 \sup_{\substack{u\in C_c^\infty(\Omega;\R)\\\Delta u\ne0}}
 \frac{\|\nabla^2u\|_{1,\infty}}{\|\Delta u\|_1}
 =2\sqrt{1-\frac1n}.
\end{equation}
For $n\ge4$,
\begin{equation}\label{new:hs:all-dimensional-bounds}
 2\sqrt{\frac23}
 \le\|H_n\|_{L^1(\R^n;\R)\to L^{1,\infty}}
 \le\|H_n\|_{L^1(\R^n;\mathbb C)\to L^{1,\infty}}
 \le2\sqrt{1-\frac1n}.
\end{equation}
All lower bounds are obtained by taking $f=-\Delta u$ with real
$u\in C_c^\infty((0,1)^n)$.
\end{theorem}

The upper estimates are those of Theorem~\ref{thm:hessian-upper}.
For the lower estimates we use the smooth-realization Lemma~\ref{new:lem:realization}
through the following consequence.

\begin{lemma}\label{new:hs:lower}
Let $(M_k)_{k=0}^N$ be a finite real matrix martingale satisfying
the hypotheses of Lemma~\ref{new:lem:realization}. Suppose
$|M_N|_{\mathrm{HS}}=R>0$ almost surely and $m=\mathbb E|\operatorname{tr} M_N|>0$.
Then there are $u_j\in C_c^\infty((0,1)^n;\R)$ and $\lambda_j\uparrow R$
such that
\begin{equation}\label{new:hs:ratio-limit}
 \frac{\lambda_j|\{x:|H_n(-\Delta u_j)(x)|_{\mathrm{HS}}>\lambda_j\}|}
      {\|\Delta u_j\|_1}\longrightarrow\frac Rm.
\end{equation}
In particular, the real weak-type norm of $H_n$ is at least $R/m$.
\end{lemma}

\begin{proof}
Lemma~\ref{new:lem:realization} gives real potentials whose Hessians equal the terminal
matrices on disjoint open sets with the prescribed limiting
probabilities. Their union has measure tending to one, and the
Hessians are uniformly bounded on the discarded sets. As in the
proof of Proposition~\ref{new:prop:finite-lower}, $\|\Delta u_j\|_1\to m>0$.
Discarding finitely many terms makes these norms positive.
Since $H_n(-\Delta u_j)=\nabla^2u_j$, choosing
$\lambda_j=R(1-1/(j+1))$ makes the level-set measure tend to one.
This proves \eqref{new:hs:ratio-limit}.
\end{proof}

\begin{proof}[Proof of Theorem~\ref{new:thm:hessian-sharpness}]
For $n=2$, let $\varepsilon_1,\varepsilon_2$ be independent symmetric
signs and put
\[
 M_0=0,\qquad M_1=\varepsilon_1e_1e_1^T,\qquad
 M_2=M_1+\varepsilon_2e_2e_2^T.
\]
Its increments satisfy the rank-one condition \eqref{new:cx:matrix-increments}, and $|M_2|_{\mathrm{HS}}=\sqrt2$, while
$\mathbb E|\operatorname{tr} M_2|=(2+0+0+2)/4=1$.
Lemma~\ref{new:hs:lower} gives the lower bound $\sqrt2$,
which equals the upper bound \eqref{new:hs:upper}.

For $n=3$, let $\varepsilon_1,\varepsilon_2,\varepsilon_3$ be independent
symmetric signs and put
$M_k=\sum_{j=1}^k\varepsilon_je_je_j^T$ for $k=0,1,2,3$.
Given $\varepsilon=(\varepsilon_1,\varepsilon_2,\varepsilon_3)$,
choose $i=1$ if all signs agree; otherwise choose the unique $i$
such that $\varepsilon_j=-\varepsilon_i$ for $j\ne i$.
Conditionally on $\varepsilon$, choose $\eta\in\{-2,2\}$ with
\begin{equation}\label{new:hs:final-split}
 \mathbb P(\eta=2\mid\varepsilon)=\frac{2+\varepsilon_i}{4},\qquad
 \mathbb P(\eta=-2\mid\varepsilon)=\frac{2-\varepsilon_i}{4},\qquad
 M_4=M_3+(\eta-\varepsilon_i)e_ie_i^T.
\end{equation}
The direction $e_i$ is predictable and
$\mathbb E(\eta\mid\varepsilon)=\varepsilon_i$, so this is again an
admissible martingale. Its two unchanged diagonal entries agree,
hence $|M_4|_{\mathrm{HS}}=\sqrt6$ and $X=\operatorname{tr} M_4$ satisfies $|X|\in\{0,4\}$.
Writing $Y=\operatorname{tr} M_3$, we have
\[
 \mathbb E X^2=\mathbb E Y^2+\mathbb E(\eta-\varepsilon_i)^2=3+3=6,
 \qquad \mathbb E|X|=\tfrac14\mathbb E X^2=\tfrac32.
\]
Here the mixed term vanishes by conditional expectation, and
$\mathbb E((\eta-\varepsilon_i)^2\mid\varepsilon)=4-1=3$.
Lemma~\ref{new:hs:lower} gives
$\sqrt6/(3/2)=2\sqrt{2/3}$, again equal to the upper bound \eqref{new:hs:upper}.
This proves \eqref{new:hs:exact-values} for real- and complex-valued $f$.

For $n\ge4$, replace $M_k$ by $\operatorname{diag}(M_k,0_{n-3})$.
Its rank-one increments, terminal Hilbert--Schmidt norm, and
expected absolute trace are unchanged.
Lemma~\ref{new:hs:lower} and Theorem~\ref{thm:hessian-upper}
therefore give \eqref{new:hs:all-dimensional-bounds}.
Finally, choose $x_0+\rho(0,1)^n\subset\Omega$ and set
$v_j(x)=\rho^2u_j((x-x_0)/\rho)$. Then
\[
 \|\nabla^2v_j\|_{1,\infty}=\rho^n\|\nabla^2u_j\|_{1,\infty},
 \qquad \|\Delta v_j\|_1=\rho^n\|\Delta u_j\|_1.
\]
The quotients are unchanged, proving \eqref{new:hs:open-set-sharpness}.
The exact operator norms for $n\ge4$ remain undetermined.

\end{proof}

\section{Sharpness of the disk bound}\label{app:disk-sharpness}

\begin{theorem}
\label{thm:disk-sharpness}
For every $c\in\mathbb C$, $r\ge0$, and fixed dimension $n\ge1$,
the best common weak-type $(1,1)$ coefficient for the scalar
L\'evy ratios in Lemma~\ref{lem:levy-disk} is
$r+\max\{r,|c|\}$. It remains optimal for nonnegative
$f\in C_c^\infty(\mathbb R^n)$, with no Gaussian part and one
fixed symmetric four-point jump measure.
\end{theorem}

\begin{proof}
Lemma~\ref{lem:levy-disk} gives the upper bound. On the line
fix an irrational $\alpha>0$ and take
\begin{equation}\label{eq:levy-sharp-symbol}
 \nu=\tfrac12(\delta_1+\delta_{-1}+\delta_\alpha+\delta_{-\alpha}).
\end{equation}
The denominator vanishes only at zero. If $c=r=0$, the result is
immediate. If $|c|>r$, the constant modulation $c+rc/|c|$ gives
a constant multiplier of modulus $|c|+r$ almost everywhere.
Nonnegative smooth approximations to an interval indicator give
this lower bound.

Suppose $|c|\le r$ and $r>0$. Give the jumps $\pm1$ modulation
$c+r$ and the jumps $\pm\alpha$ modulation $c-r$. The multiplier
has the continuous representative
\[
 \widetilde m(\xi)
 =c+r\frac{\cos(\alpha\xi)-\cos\xi}{2-\cos\xi-\cos(\alpha\xi)}
 \quad(\xi\ne0),\qquad
 \widetilde m(0)=c+r\gamma,\qquad
 \gamma=\frac{1-\alpha^2}{1+\alpha^2}.
\]
Let $C$ be its weak-type coefficient on nonnegative
$f\in C_c^\infty(\mathbb R)$. Nonnegative approximation in
$L^1\cap L^2$ and Fatou's lemma for strict level sets extend this coefficient to
bounded, compactly supported $f\ge0$.

Fix an integer $N\ge2$. Irrational rotation supplies positive
integers $j_\ell$ such that
$\alpha(j_\ell+1/N)\to0$ modulo $\mathbb Z$. Put
$\beta_\ell=2\pi(j_\ell+1/N)$. For every fixed $k\in\mathbb Z$,
\[
 \widetilde m(k\beta_\ell)\longrightarrow
 \begin{cases}
 c+r,&N\nmid k,\\
 c-r,&N\mid k,\ k\ne0,\\
 c+r\gamma,&k=0.
 \end{cases}
\]
For a nonzero multiple of $N$, the first jump factor vanishes
exactly and the second is nonzero. If $N\nmid k$, the second tends
to zero while the first stays positive.
On $\mathbb T=\mathbb R/(2\pi\mathbb Z)$ with normalized Haar measure,
let $F(x)=\sum_k\widehat F(k)e^{ikx}$ be a nonnegative trigonometric
polynomial. Fix $\beta=\beta_\ell$ and put
\[
 H_\beta(x)=\sum_k\widetilde m(k\beta)\widehat F(k)e^{ikx},\qquad
 \chi_R=\mathbf1_{[-R,R]},\qquad f_R(x)=\chi_R(x)F(\beta x).
\]
Continuity of $\widetilde m$ at each $k\beta$ and Plancherel give
\begin{equation}\label{eq:levy-window-transfer}
 \lim_{R\to\infty}\frac1{2R}
 \|T_{\widetilde m}f_R-\chi_R H_\beta(\beta\,\cdot)\|_2^2=0.
\end{equation}
Indeed, for each Fourier mode the normalized squared error is a fixed
multiple of
\[
 \int_{\mathbb R}|\widetilde m(k\beta+\eta/R)-\widetilde m(k\beta)|^2
                  |\widehat{\chi_1}(\eta)|^2\,d\eta\longrightarrow0.
\]
For $0<\varepsilon<\lambda$, periodic averaging, Chebyshev's inequality
in \eqref{eq:levy-window-transfer}, and the real-line weak estimate
at level $\lambda-\varepsilon$ give
\[
 (\lambda-\varepsilon)m_{\mathbb T}\{|H_\beta|>\lambda\}
 \le C\int_{\mathbb T}F.
\]
Let $\varepsilon\downarrow0$, then $\ell\to\infty$. The finite Fourier
sums converge uniformly, so the limiting circle operator satisfies
\begin{equation}\label{eq:levy-circle-operator}
 \bigl\|[cI+r(I-2P_N)+r(1+\gamma)P_0]F\bigr\|_{L^{1,\infty}(\mathbb T)}
 \le C\|F\|_{L^1(\mathbb T)},
\end{equation}
where $P_NF=N^{-1}\sum_{j=0}^{N-1}F(\,\cdot+2\pi j/N)$ and
$P_0F=\int_{\mathbb T}F$. The term $r(1+\gamma)P_0$ gives the
multiplier its value $c+r\gamma$ at zero.

Nonnegative Fej\'er approximation and $L^2$ boundedness of the circle
operator extend this estimate to $F=\mathbf1_J$, where $J$ is an
interval of normalized length $0<\tau<1/N$. Its $N$ translates
are disjoint. On the $N-1$ translates other than $J$, the circle
operator applied to $\mathbf1_J$ equals
$-2r/N+r(1+\gamma)\tau$, independently of $c$. Its absolute value
is $2r/N-r(1+\gamma)\tau>0$. Taking levels increasing to this value yields
\[
 C\tau\ge (N-1)\tau
       \left(\frac{2r}{N}-r(1+\gamma)\tau\right).
\]
For fixed $N$ let $\tau\downarrow0$, and then let $N\to\infty$.
Thus $C\ge2r$. The jump measure has remained fixed throughout.

For $n>1$, place the same jumps on the first coordinate axis.
The denominator now vanishes on the null hyperplane $\{\xi_1=0\}$;
the operator is the one-dimensional multiplier acting in that
coordinate. Tensoring the tests with a unit-box indicator preserves
the weak ratio. Nonnegative smooth approximation in $L^1\cap L^2$ and Fatou's lemma give the
same lower bound in every dimension.
\end{proof}

\section{\texorpdfstring{$L^2$}{L\texttwosuperior} estimates for the inverse Gaussian measure}
\label{app:inverse-ou}
The inverse Mehler semigroup is positive and contractive on
$L^1(\mu)$ and $L^2(\mu)$, and strongly continuous on both spaces
\cite[Propositions~3.1 and~3.3]{InverseSpectrum}. By subordination the
same holds for $e^{-tL^{1/2}}$.

Let $\gamma$ be standard Gaussian measure. In the coordinates
$z=Q_\infty^{-1/2}x$, define the unitary map $U:L^2(\gamma)\to L^2(\mu)$ by
\[
 Uv(x)=(2\pi)^{-n/4}(\det Q_\infty)^{-1/4}e^{-|z|^2/2}v(z).
\]
Choose orthonormal coordinates in which
$\tfrac12 Q_\infty^{-1/2}QQ_\infty^{-1/2}=\operatorname{diag}(d_i)$.
The Lyapunov identity $FQ_\infty+Q_\infty F^T=-Q$ gives
$A+A^T=-2\operatorname{diag}(d_i)$ and $a=-\operatorname{tr}F$.
Write $b_i=\partial_{z_i}$ and $b_i^*=z_i-\partial_{z_i}$.
On Hermite polynomials the conjugation formula
\cite[Lemma~4.2 and (4.8)]{InverseSpectrum} gives
\[
 T=U^{-1}LU=aI-\sum_{i,k}A_{ik}b_i^*b_k .
\]
Let $h_\alpha$ be the orthonormal Hermite polynomials in $L^2(\gamma)$.
Each $E_m=\operatorname{span}\{h_\alpha:|\alpha|=m\}$ is invariant
under $T$. For $T_m=T|_{E_m}$ and $S_m=(T_m+T_m^*)/2$,
\[
 S_mh_\alpha=s_\alpha h_\alpha,\qquad
 s_\alpha=\sum_i d_i(\alpha_i+1),\qquad
 \ell_m:=a+md_1\le s_\alpha\le a+md_n\le\kappa\ell_m .
\]
For $v_t=e^{-tT_m}v$, we have
$\frac{d}{dt}\|v_t\|^2=-2\langle S_mv_t,v_t\rangle\le-2\ell_m\|v_t\|^2$.
Thus $\|e^{-tT_m}\|\le e^{-t\ell_m}$ and hence, by the
Laplace integral, $\|T_m^{-r}\|\le\ell_m^{-r}$ for $r>0$.

Put $P=Q^{1/2}Q_\infty^{-1/2}$, so $P^TP=2\operatorname{diag}(d_i)$.
The conjugates of $D_1,D_2$ are $-P(b_i^*)_i$ and
$P(b_i^*b_k^*)_{ik}P^T$, respectively. For $v=\sum_{|\alpha|=m}
v_\alpha h_\alpha$, the identity
$b_i^*h_\alpha=\sqrt{\alpha_i+1}\,h_{\alpha+e_i}$ therefore gives
\begin{align*}
 \|D_1Uv\|_2^2
   &=2\langle S_mv,v\rangle,\\
 \|D_2Uv\|_2^2
   &=4\sum_{|\alpha|=m}
       \left(s_\alpha^2+\sum_i d_i^2(\alpha_i+1)\right)|v_\alpha|^2 .
\end{align*}
The inner sum is at most $d_n s_\alpha$. Using $d_n=\kappa d_1$
and the preceding bound for $T_m^{-r}$ with $r=1/2$ and $r=1$, we obtain
\begin{align*}
 \|D_1Uv\|_2^2
   &\le 2\kappa\ell_m\|v\|_2^2
    \le 2\kappa\|T_m^{1/2}v\|_2^2,\\
 \|D_2Uv\|_2^2
   &\le 4\kappa^2(\ell_m^2+d_1\ell_m)\|v\|_2^2
    \le 4\kappa^2(1+d_1/a)\|T_mv\|_2^2 .
\end{align*}

If $A$ is normal, the commutation relations $[b_i,b_k^*]=\delta_{ik}I$
give
$[T_m,T_m^*]=\sum_{i,k}(AA^T-A^TA)_{ik}b_i^*b_k|_{E_m}=0$.
Thus $aI\le S_m\le |T_m|$ in a common orthonormal eigenbasis. The
two Hermite identities above now give
\[
 \|D_1Uv\|_2^2\le 2\|T_m^{1/2}v\|_2^2,\qquad
 \|D_2Uv\|_2^2\le 4(1+d_n/a)\|T_mv\|_2^2 .
\]

For $j=1,2$, each component of $U^{-1}D_jU$ maps $E_m$ into $E_{m+j}$.
Summing in $m$ gives the estimates on finite Hermite sums. The
orthogonal projections onto $\bigoplus_{m\le N}E_m$ commute with
$e^{-tT}$ and hence with $T^{1/2}$ and $T$ on their domains. Hermite
truncation and closedness of the distributional derivatives therefore
give the estimates on $D(L^{1/2})$ and $D(L)$. The density of $\mu$ is smooth and strictly
positive. Since $Q>0$ and $D(L)\subset D(L^{1/2})$, the two estimates
yield $D(L^{j/2})\subset W^{j,2}_{\mathrm{loc}}$ for $j=1,2$.

\ifemsstyle\else
\begin{samepage}
\bigskip
\noindent
Rodrigo Ba\~nuelos\\
Department of Mathematics, Purdue University,
West Lafayette, IN 47907, USA\\
\texttt{banuelos@purdue.edu}

\medskip
\noindent
M\"ahdi Hormozi\\
Beijing Institute of Mathematical Sciences and Applications,
Beijing 101408, China\\
\texttt{hormozi@bimsa.cn}

\medskip
\noindent
Alexander Volberg\\
Department of Mathematics, Michigan State University,
East Lansing, MI 48824, USA\\
\texttt{volberg@msu.edu}

\end{samepage}
\fi
\end{document}